\documentclass[11pt,a4paper]{article}
\usepackage[margin=26mm]{geometry}
\usepackage{amsmath,amssymb,amsthm,mathtools,booktabs,array,graphicx}
\usepackage{tikz}
\usepackage{pgfplots}
\pgfplotsset{compat=1.17}
\usetikzlibrary{arrows.meta,positioning}
\usepackage[hidelinks]{hyperref}
\numberwithin{equation}{section}
\newtheorem{theorem}{Theorem}[section]
\newtheorem{lemma}[theorem]{Lemma}
\newtheorem{proposition}[theorem]{Proposition}
\newtheorem{corollary}[theorem]{Corollary}
\theoremstyle{remark}\newtheorem{remark}[theorem]{Remark}\newtheorem{example}[theorem]{Example}

\newcommand{\dd}{\,\mathrm d}
\newcommand{\X}{C^{2,\alpha}}
\newcommand{\Hs}{H^{1/2}}
\newcommand{\Hm}{H^{-1/2}}

\newcommand{\sphere}{\mathbb S^{N-1}}
\newcommand{\K}{\mathcal K}
\newcommand{\Y}{C^{1,\alpha}}
\newcommand{\av}[1]{\langle #1\rangle}
\newcommand{\A}{\mathcal A}
\newcommand{\vcor}{\mathsf c_{\mathrm{vol}}}
\newcommand{\doi}[1]{\href{https://doi.org/#1}{doi:\nolinkurl{#1}}}
\newcommand{\ind}{\operatorname{ind}^-}
\newcommand{\nul}{\operatorname{nul}}

\title{Sharp Moment Thresholds, Nonlinear Stability and Symmetry Breaking in a Navier Product-Flux Problem}
\author{M. Barkatou \and M. El Morsalani}
\date{December 2026}
\begin{document}
\maketitle
\begin{abstract}
For a fixed bounded nonnegative radial source supported inside a ball, we study the shape energy $K_g(\Omega)=g|\Omega|-\frac12\int_\Omega u_\Omega^2$, where $-\Delta u=f$ with zero Dirichlet data. The normalized second radial moment $\mu$ determines sharp nonlinear stability thresholds: the stationary ball is a quantitative local minimum precisely for $\mu<(N-2)/(N-1)$ without a volume constraint and for $\mu<(N+1)/(N+2)$ at fixed volume. The respective attainable equality cases exhibit cubic and quartic instability. At the degree-one threshold an equivariant Lyapunov--Schmidt reduction gives an explicit reduced quartic and a subcritical rotational orbit of genuinely nonspherical stationary domains, of Morse index one and nullity $N-1$ on the fixed-volume constraint. We obtain the leading deformation, a local minimax energy barrier and sharp neighbourhood scales. The constant flux on the orbit also gives nonuniqueness for the prescribed-price problem without a volume constraint. In dimension two an exact quadratic conformal family realizes the branch. All estimates apply to discontinuous bounded sources with a positive interior collar; the degree-zero threshold gives a separate radial fold. An explicit constrained Morse-index formula completes the local spectral picture. A separate global comparison for decreasing radial sources follows from quantitative Talenti theory.
\end{abstract}
\noindent\textbf{Keywords:} shape Hessian; Navier problem; overdetermined boundary conditions; radial moments; symmetry breaking; energy barrier; local shape stability; fold; Talenti comparison.\\
\textbf{MSC 2020:} 49Q10, 35N25, 35J40, 35B35.

\section{Introduction}
Overdetermined elliptic boundary conditions arise when a domain is itself an unknown in a PDE-constrained variational problem. In the Navier system
\begin{equation}\label{eq:system}
-\Delta u=f,\qquad -\Delta v=u\quad\text{in }\Omega,\qquad u=v=0\quad\text{on }\partial\Omega,
\end{equation}
the product $q=(\partial_\nu u)(\partial_\nu v)$ is the shape derivative density associated with the squared Dirichlet state. A constant prescribed product yields a free-boundary condition. The question here is not simply whether a ball solves this condition, but when it is a local minimizer, how optimality is lost, and whether other nearby stationary shapes can compete with it.

\subsection{Context and relation to existing results}
Fourth-order overdetermined problems have been treated by symmetry methods and integral identities, including \cite{PS,Dalmasso,Symmetry,Okamoto,BarkatouKhatmi2008ANZIAM}. The product condition and associated shape functional occur in the work of Khatmi and Barkatou \cite{KB,Barkatou2020}; variable-data existence and related flux inequalities are studied in \cite{Barkatou2023,BKE}. The regularity of free boundaries for a coupled product-of-fluxes system is studied in \cite{MTV}. Our model keeps the source fixed in space with support separated from the moving boundary. This differs from constant forcing throughout the moving domain and does not require differentiability of the source across its discontinuities. It is also important not to identify the product condition with other fourth-order overdetermined boundary conditions for which symmetry or perturbative existence is known; see e.g. \cite{GS,Okamoto}.

The functional $J_c(\Omega)=c|\Omega|-\frac12\int_\Omega u_\Omega^2$ and its first shape derivative were already introduced by Khatmi and Barkatou \cite{KB}; neither is claimed as a new contribution here. The existence results for the coupled product-flux problem cited above are sufficient conditions; the quadrature-surfaces criterion in \cite{Barkatou2010} instead concerns the scalar problem, not the coupled system \eqref{eq:system}.

The radial variational equation and its radial fold criteria in dimension three appear in \cite[Section 6.5, (15)--(16)]{BKE}; the same work studies two-moment dependence and non-spherical solutions for spatially varying boundary data. The problem studied here instead has a fixed radial source and a constant product flux. Our focus is the nonlinear energy at the two degenerate quadratic thresholds and the bifurcation of nonspherical stationary domains at the degree-one threshold. The reduced quartic differs from the quartic along translations because the degree-two spherical mode produces an explicit strictly negative energy correction through the relaxation of the complementary variables. Related perturbative existence for other fourth-order overdetermined conditions is studied in \cite{GS,Okamoto}. All spectral and reduction arguments used here are provided below.

Our positive results use the two-norm strategy of Dambrine and Lamboley \cite{DL}, within standard shape-calculus frameworks \cite{DZ,HP,BFL}. The second variation has order one, so coercivity is measured in $H^{1/2}$ while admissible graphs are taken in $C^{2,\alpha}$. The central analytical ingredients are strong analytic dependence of the flux and a direct weak-norm Hessian comparison. These justify the equivariant reduction and the quantitative stability scale.

A separate global estimate is available for bounded radially nonincreasing sources, including the centered characteristic source $f=\mathbf 1_{B_a}$. The sharp quantitative Talenti inequality of Acampora, Lamboley and Mazari-Fouquer \cite{ALMF} controls the Talenti deficit by the squared Fraenkel asymmetry of the domain and a source-asymmetry term. For a radially nonincreasing source the infimum of the latter is zero, so their theorem yields a global lower bound in terms of $\A(\Omega)^2$ for equal-volume domains containing $B_a$. This is distinct from the local spectral $H^{1/2}$ estimate proved here: the local estimate resolves the frequency dependence of smooth boundary perturbations, whereas the Talenti comparison measures a global asymmetry. Both are stated and compared in Section~\ref{sec:talenti}.

\subsection{Shape-optimization interpretation}
The fixed-source thresholds distinguish a locally optimal ball from a saddle and provide exact benchmarks for shape-Hessian algorithms and continuation at loss of coercivity, for this maximal-compliance problem (the thresholds are not those of classical compliance minimization). On smooth domains the Navier state $v$ minimizes $\frac12\int_\Omega(\Delta w)^2-\int_\Omega fw$ over $H^2(\Omega)\cap H^1_0(\Omega)$, with minimum $-\frac12\int_\Omega u^2$ by Green's formula. Hence $K_g$ is a reduced plate-type energy with a volume cost, or equivalently at fixed volume a maximization of the compliance $\int_\Omega fv$; see \cite{GGS}. The analysis concerns this variational model, rather than mechanical buckling or global domain optimization.

\subsection{Contributions and scope}
Theorems~\ref{thm:main} and \ref{thm:rigidity} classify nonlinear stability and the radial fold. The exact translation identity (Theorem~\ref{thm:translation}) resolves the degree-one equality case and supplies a finite-displacement instability test. Theorem~\ref{thm:branch} identifies the complete local constrained stationary set near the attainable critical moment, the explicit reduced quartic and nonspherical branch. The barrier analysis and Corollary~\ref{cor:scale} quantify the loss of local rigidity. A planar conformal solution gives an independent exact realization (Proposition~\ref{prop:planar}). Section~\ref{sec:talenti} adds the global Talenti comparison for bounded radially nonincreasing sources; Remark~\ref{rem:morse} records the general constrained Morse index and nullity as functions of $\mu$. In applications, the branch and its barrier distinguish the centered configuration from geometrically distinct stationary configurations, and provide analytic benchmarks for constrained shape optimization and continuation.

All local statements use embedded $C^{2,\alpha}$ graphs, which parametrize every sufficiently close regular boundary, not just rotationally symmetric ones. The fixed source remains strictly enclosed by the domain: this is the localized-load model and ensures that deformation does not truncate the source. The translation sign result is confined to the stated support-separated interval. The local reduction requires an attainable critical ball with a positive collar and does not address global bifurcation, support-crossing domains or arbitrary nonradial sources.

A specific interpretation applies to the degree-one spherical harmonics. Since the source is fixed in space, translating the domain while leaving the source unchanged is not a symmetry of the problem. Thus the degree-one modes are genuine volume-tangent perturbations and are not automatically neutral; they enter the coercivity criterion and produce the threshold $\mu_1$. If the source and the domain were translated simultaneously, one would obtain a different deformation model with a translation symmetry.

\paragraph{Scope of the critical regime.}
Attainability $R_*>a$ is equivalent to $b/a^2>\mu_1$ and, since $b<a^2$, implies $a/R_*>\sqrt{\mu_1}$: the source must have sufficiently large mean-square radius relative to its support radius (for example a thin shell), and the collar $(R_*-a)/R_*$ is smaller than $1-\sqrt{\mu_1}\approx 1/(2(N+2))$. The bifurcation therefore lives in a narrow geometric regime, which becomes thinner as $N$ grows. Radially nonincreasing sources never reach it (Section~\ref{sec:examples}).

\section{Setting and main results}\label{sec:setting}
Fix $N\ge2$, $R>0$, $0<\alpha<1$, and $f=f(|x|)\in L^\infty(\mathbb R^N)$, $f\ge0$, $f\not\equiv0$, supported in $\overline B_a$ for some $a<R$. For the local graph estimates the domains contain $\overline B_a$ with a uniform positive collar; the finite-translation formulas only require positive separation at each displacement. The source is not transported under a deformation. Set $S=|\sphere|$ and
\begin{equation}\label{eq:moments}
M=\int_0^R f(r)r^{N-1}\dd r,\qquad
J_2=\int_0^R f(r)r^{N+1}\dd r,\qquad b=J_2/M,\qquad \mu=b/R^2.
\end{equation}
Here $M>0$ and $0<\mu<a^2/R^2<1$. Write $\Gamma=\partial\Omega$, with outward normal $\nu$, and take the curvature convention $H=\operatorname{div}_\Gamma\nu$. The states are the unique weak Dirichlet solutions of \eqref{eq:system}. Let
\begin{equation}\label{eq:K}
K_g(\Omega)=g|\Omega|-\tfrac12\int_\Omega u_\Omega^2\dd x.
\end{equation}
At $B_R$ put $U=\partial_\nu u$, $W=\partial_\nu v$ and $g_*=UW>0$. Consider graph domains $\Omega_\rho$ with boundary $(R+\rho(\theta))\theta$, $\rho\in\X(\sphere)$ small. When a norm of a graph perturbation is used, it is the standard Sobolev norm on the unit sphere; equivalent norms on $\partial B_R$ may be used. Volume preservation means $\int_\sphere(R+\rho)^N\dd\theta=SR^N$. Define
\begin{equation}\label{eq:thresholds}
\mu_0=\frac{N-2}{N-1},\qquad \mu_1=\frac{N+1}{N+2},\qquad
\mu_1-\mu_0=\frac{3}{(N-1)(N+2)}>0.
\end{equation}
\begin{theorem}[Sharp nonlinear stability classification]\label{thm:main}
Under the standing hypotheses, $B_R$ is stationary for $K_{g_*}$. The following assertions hold.
\begin{enumerate}
\item Without a volume constraint, $B_R$ is a local minimizer in the $\X$ graph topology if and only if $\mu<\mu_0$. Under this inequality there exist $c,\epsilon>0$ such that
\begin{equation}\label{eq:freecoerc}
K_{g_*}(\Omega_\rho)-K_{g_*}(B_R)\ge c\|\rho\|_{\Hs}^2,\qquad \|\rho\|_{\X}<\epsilon.
\end{equation}
\item Under exact volume preservation the corresponding necessary and sufficient condition is $\mu<\mu_1$, with the same type of quantitative bound \eqref{eq:freecoerc} on that constraint.
\item In all other attainable regimes the stationary ball is a saddle in the corresponding admissible topology: arbitrarily small smooth graph variations yield both signs of the energy difference. At $\mu=\mu_0$ ($N\ge3$), a concentric radius variation exhibits a nonzero cubic term. At $\mu=\mu_1$, an exactly volume-preserving translation exhibits a strictly negative quartic term. In fact, for $\mu\ge\mu_1$, $t\mapsto K_{g_*}(B_R(Rte))$ strictly decreases on $0<t<1-a/R$, for every unit vector $e$ (Theorem~\ref{thm:translation}).
\end{enumerate}
\end{theorem}
The conditions compare the normalized mean-square source radius with thresholds set by dimension, not the pointwise magnitude of the load. Scaling the source by a positive constant changes the stationary price and Hessian magnitude, not the thresholds. For $N=2$ the unconstrained threshold is zero and is unattainable for a nonzero bounded source; unconstrained minima of the stated form do not occur.
\begin{table}[htbp]\centering
\begin{tabular}{lll}\toprule
Source moment & Free volume & Fixed volume\\\midrule
$\mu<\mu_0$ & Strict minimum & Strict minimum\\
$\mu=\mu_0$ & Cubic saddle & Strict minimum\\
$\mu_0<\mu<\mu_1$ & Saddle & Strict minimum\\
$\mu=\mu_1$ & Saddle & Quartic saddle\\
$\mu>\mu_1$ & Saddle & Saddle\\\bottomrule
\end{tabular}
\caption{Nonlinear classification at the stationary price. The first two rows are absent in dimension two. Cubic and quartic refer to explicit paths, not all perturbations.}\label{tab:class}
\end{table}
\begin{theorem}[Local rigidity and branch stability]\label{thm:rigidity}
If $\mu<\mu_1$, there is a $\X$ graph neighbourhood of $B_R$ in which every domain with constant product flux $q=g$ on its boundary, for any constant $g$, is a ball centered at the origin. On each sufficiently nearby fixed-volume slice its centered ball is the unique stationary graph in a common slice chart and is a quantitative strict local minimum there.

If additionally $N\ge3$ and $\mu=\mu_0$, the local solution set for varying prescribed constant $g$ has a nondegenerate fold at $(g_*,B_R)$. For $g<g_*$ sufficiently close there are exactly two nearby solutions, for $g=g_*$ one, and for $g>g_*$ sufficiently close none. The outer branch is a strict unconstrained minimum, the inner an unconstrained saddle; both are strict fixed-volume minima on their own slices.
\end{theorem}
The proofs of these two theorems occupy Sections~\ref{sec:first}--\ref{sec:slices}, using the analytic estimates in Appendix~\ref{sec:analytic}. Specifically the quadratic spectrum and two-norm continuity prove the strict positive regimes; exact geometric paths resolve the kernels. The rigidity proof uses a uniform convexity estimate on a chart for neighboring volume slices. No assumption of a positive unconstrained Hessian is needed for rigidity. The uniformity of the neighbourhood in Theorem~\ref{thm:rigidity} is at a fixed subcritical reference radius; it cannot persist up to $\mu_1$. Section~\ref{sec:bifurcation} constructs the nonspherical branch, and Corollary~\ref{cor:scale} gives the sharp order of the shrinking neighbourhood.

\begin{theorem}[Symmetry breaking and barrier: summary]\label{thm:headline}
Assume the fixed radial source has an attainable critical radius $R_*=(b/\mu_1)^{1/2}>a$. Write $\delta=\mu_1-b/R^2$ and let $R$ be near $R_*$. On the exact-volume slice $|\Omega|=|B_R|$, the centered ball is the only nearby constant-product-flux domain for $\delta\le0$. For $\delta>0$ there is exactly one further rotational orbit of nearby stationary domains, genuinely nonspherical and of Morse index one and nullity $N-1$ on that slice. If $t_*$ is the length of the first-harmonic graph coordinate, then
\[
B_N=\frac{4N^3+13N^2+11N+14}{4(N+2)^2(3N+4)},\qquad
t_*^2=\frac{\delta}{4NB_N}+O(\delta^2).
\]
With energy normalized by $SM^2R^{4-N}$, the confined local minimax level between the centered minimum and a fixed endpoint on the descending side of the reduced energy is $\delta^2/(16N^2B_N)+O(\delta^3)$, in the confined-path sense of Section~\ref{sec:barrier}. The nonspherical orbit and a centered ball of a different volume solve the same prescribed constant-product-flux problem for the same fixed source. When $N=2$ the orbit is realized exactly, up to rotation, by $R P_h(\mathbb D)$ in complex coordinates, where $\mathbb D$ is the unit disk and
\[
P_h(\zeta)=\sqrt{1-2h^2}\,\zeta+h\zeta^2,\qquad h^2=2\delta/3,\qquad g_{\rm ns}=M^2/16.
\]
\end{theorem}
\begin{proof}
The local classification and index are proved in Theorem~\ref{thm:branch}, the coefficient and barrier in \eqref{eq:B} and \eqref{eq:height}, the equal-price consequence in Corollary~\ref{cor:price}, and the exact planar realization in Proposition~\ref{prop:planar}. The general constrained Morse index and nullity are given in Remark~\ref{rem:morse}; the global Talenti comparison is stated in Section~\ref{sec:talenti}.
\end{proof}

\section{First variation and spherical spectrum}\label{sec:first}
\subsection{Radial states and stationarity}
For any $s$ close to $R$ with $s>a$, let $m(r)=\int_0^r f(\tau)\tau^{N-1}\dd\tau$. The radial Dirichlet state on $B_s$ is
\[
u_s(r)=\int_r^s m(\tau)\tau^{1-N}\dd\tau,
\qquad \partial_su_s=M s^{1-N}.
\]
Testing against the torsion solution $(s^2-r^2)/(2N)$ gives
\begin{equation}\label{eq:torsion}
\int_{B_s}u_s\dd x=\frac{SM}{2N}(s^2-b).
\end{equation}
Integrating the equation for $v$ yields
\begin{equation}\label{eq:radialflux}
U_s=-\frac{M}{s^{N-1}},\quad W_s=-\frac{M(s^2-b)}{2Ns^{N-1}},\quad q(s)=\frac{M^2}{2N}(s^2-b)s^{2-2N}.
\end{equation}
These identities use only the two moments. At $s=R$ we write $U,W$ and $g_*=q(R)$.

\subsection{Shape derivative}
We use Eulerian derivatives for deformations of the domain, treating $f$ as fixed. For clarity all formulas here are justified in the graph neighbourhood by the differentiability proof in Appendix~\ref{sec:analytic}. Let $V$ be the physical velocity of a deformation and $\phi=V\cdot\nu$ its normal speed. The state derivatives $u',v'$ solve
\begin{equation}\label{eq:linearstates}
-\Delta u'=0,\quad u'=-U\phi;\qquad
-\Delta v'=u',\quad v'=-W\phi,
\end{equation}
where the boundary values are on $\Gamma$ and $U,W$ denote its (in general nonconstant) physical normal traces. By transport differentiation the boundary term in the derivative of $\int u^2$ vanishes. Testing the adjoint equation against $u'$ and using $v=0$ and $\Delta u'=0$ gives
\[
\int_\Omega uu'\dd x=-\int_\Gamma W u'\dd\sigma=\int_\Gamma UW\phi\dd\sigma.
\]
Consequently
\begin{equation}\label{eq:firstvariation}
DK_g(\Omega)[V]=\int_\Gamma(g-UW)\phi\dd\sigma.
\end{equation}
It follows that the centered ball is stationary at $g_*$, and stationarity on a smooth fixed-volume slice is equivalent to constant $UW$; the exact chart proof is given below.

For the material derivative of the normal fluxes, write $V^\tau=V-\phi\nu$. Since $\nabla u=U\nu$ on $\Gamma$ and $\dot\nu\perp\nu$, differentiation of the trace gives
\begin{equation}\label{eq:material}
\dot U=\partial_\nu u'-HU\phi+V^\tau\cdot\nabla_\Gamma U,
\qquad \dot W=\partial_\nu v'-HW\phi+V^\tau\cdot\nabla_\Gamma W.
\end{equation}
Indeed $u_{\nu\nu}=-HU$ and $v_{\nu\nu}=-HW$ by the source-free collar and the zero boundary trace of $u$. The mixed Hessian terms are tangential derivatives of $U,W$. The tangential terms must be included for general graph velocities; at a ball with radial states they vanish.

\subsection{The shape Hessian}\label{sec:spectrum}
Let $Z_\zeta$ be the harmonic extension of boundary data $\zeta$ on $B_R$, $\Lambda_R\zeta=\partial_\nu Z_\zeta$, and define $P_R\zeta=\partial_\nu p_\zeta$ where $-\Delta p_\zeta=Z_\zeta$, $p_\zeta=0$ on the boundary. Green identities give
\begin{equation}\label{eq:operators}
\langle\xi,\Lambda_R\zeta\rangle=\int_{B_R}\nabla Z_\xi\cdot\nabla Z_\zeta,
\qquad \langle\xi,P_R\zeta\rangle=-\int_{B_R} Z_\xi Z_\zeta.
\end{equation}
At the stationary ball, the second derivative of \eqref{eq:firstvariation} in a graph direction reduces to $-D(UW)$ against that direction, since $g_*-UW=0$. From \eqref{eq:linearstates}, $u'=-Z_{U\phi}$ and $v'=-Z_{W\phi}-p_{U\phi}$. Thus \eqref{eq:material} yields
\begin{equation}\label{eq:hessian}
D^2K_{g_*}(B_R)[\phi,\phi]=\int_{\partial B_R}\left[\phi W\Lambda_R(U\phi)+\phi U\Lambda_R(W\phi)+\phi U P_R(U\phi)+2g_*H\phi^2\right]\dd\sigma.
\end{equation}
Here $\phi$ is interpreted as the initial normal graph speed; at stationarity the value does not depend on the acceleration of a path. In particular the stationary quadratic form also represents the second derivative on exact fixed-volume curves with zero-mean initial speed.
\begin{proposition}[Order-one spectral form]\label{prop:spec}
For spherical harmonics of degree $\ell\ge0$ on $\partial B_R$, the Hessian eigenvalue (relative to surface $L^2(\partial B_R)$) is
\begin{equation}\label{eq:Q}
Q_\ell=M^2R^{3-2N}\left[\frac{(N-1+\ell)(1-\mu)}{N}-\frac{1}{2\ell+N}\right].
\end{equation}
It is strictly increasing with $\ell$ and grows linearly. The self-adjoint operator is
\begin{equation}\label{eq:operator}
\mathcal H_R=2g_*\Lambda_R+\frac{2(N-1)g_*}{R}I-RU^2(2R\Lambda_R+NI)^{-1}.
\end{equation}
Its principal symbol is $2g_*|\xi|$ in the metric of the sphere of radius $R$, and its quadratic form domain is $H^{1/2}(\partial B_R)$.
\end{proposition}
\begin{proof}
For a degree-$\ell$ harmonic $Y_\ell$, its extension is $(r/R)^\ell Y_\ell(\theta)$, so $\Lambda_RY_\ell=(\ell/R)Y_\ell$. The zero-boundary solution is
\[
p_{Y_\ell}(r,\theta)=\frac{(R^2-r^2)(r/R)^\ell}{2(2\ell+N)}Y_\ell(\theta),
\]
which gives $P_RY_\ell=-R Y_\ell/(2\ell+N)$. This explicit Poisson calculation checks the signs in \eqref{eq:operators}. Substitute into \eqref{eq:hessian}, using $H=(N-1)/R$, to obtain
\[
Q_\ell=\frac{2g_*(N-1+\ell)}{R}-\frac{RU^2}{2\ell+N}.
\]
Equation \eqref{eq:radialflux} gives \eqref{eq:Q}. Since $1-\mu>0$, the successive differences are strictly positive. Formula \eqref{eq:operator} follows by diagonalization; the principal part is that of the positive Dirichlet-to-Neumann operator. More directly, in a spherical harmonic orthonormal basis of the unit sphere, if $\phi=\sum_{\ell,j}a_{\ell j}Y_{\ell j}$, then the form is $R^{N-1}\sum_{\ell,j}Q_\ell|a_{\ell j}|^2$. The weights are comparable after addition of a positive constant to $(1+\ell(\ell+N-2))^{1/2}$; the closed form is therefore semibounded on $H^{1/2}$. The spectral self-adjoint realization has operator domain $H^1$.
\end{proof}
\begin{remark}[Integral form of the Hessian]\label{rem:integral}
The second variation \eqref{eq:hessian} can equivalently be written in the operator notation of the boundary fluxes as
\[
D^2K_{g_*}(B_R)[\phi,\phi]=\int_{\partial B_R}\phi\Big[W\Lambda_R(\phi U)+U\Lambda_R(\phi W)+U P_R(\phi U)\Big]\dd\sigma+2g_*\int_{\partial B_R}H\phi^2\dd\sigma.
\]
This equivalent integral form displays the Dirichlet-to-Neumann, auxiliary Poisson and curvature terms separately. The operator form \eqref{eq:operator} follows by diagonalization. In particular, although $P_R$ is nonpositive as a boundary operator by \eqref{eq:operators}, its contribution to the quadratic form appears with a plus sign in front of $P_R$, consistent with its negative contribution to the spherical eigenvalues in \eqref{eq:Q}.
\end{remark}
In particular
\begin{equation}\label{eq:low}
Q_0=\frac{M^2R^{3-2N}}{N}[(N-2)-(N-1)\mu],\qquad Q_1=M^2R^{3-2N}(\mu_1-\mu).
\end{equation}
The full form is strictly coercive precisely when $Q_0>0$; its restriction to mean-zero functions is strictly coercive precisely when $Q_1>0$. At the respective thresholds the kernels are the constants and the degree-one harmonics (on the constrained space), and all higher admissible eigenvalues are positive. Negative directions appear when the relevant threshold is exceeded. Coercivity means a uniform lower bound by a positive multiple of the squared $H^{1/2}$ norm, not merely pointwise positivity on smooth directions. The nonlinear equality cases need separate arguments.

\begin{remark}[Constrained Morse index and nullity]\label{rem:morse}
The spectral formula \eqref{eq:Q} gives the constrained index and nullity at the stationary ball as functions of $\mu$. For $\ell\ge1$, the constrained eigenvalue $Q_\ell$ vanishes at the unique threshold
\begin{equation}\label{eq:muell}
\mu_\ell=1-\frac{N}{(N-1+\ell)(2\ell+N)},
\end{equation}
which is strictly increasing in $\ell$ and tends to $1$; in particular $\mu_1<\mu_2<\dots$ and $\mu_0<\mu_1$. On the exact fixed-volume tangent space of $C^{2,\alpha}$ graphs near $B_R$, the constrained Hessian $D^2K_{g_*}(B_R)$ has Morse index
\begin{equation}\label{eq:morseindex}
\ind(\mathcal H_R)=\sum_{\substack{\ell\ge1\\ \mu>\mu_\ell}} d_{N,\ell},
\end{equation}
where $d_{N,\ell}=\dim\mathcal H_\ell$, and nullity
\begin{equation}\label{eq:nul}
\nul(\mathcal H_R)=\begin{cases}
d_{N,\ell} & \text{if } \mu=\mu_\ell \text{ for some } \ell\ge1,\\
0 & \text{otherwise}.
\end{cases}
\end{equation}
The sum \eqref{eq:morseindex} is finite since $\mu_\ell\to1$. At $\mu=\mu_1$, $Q_1=0$ and $Q_\ell>0$ for $\ell\ge2$, so $\ind(\mathcal H_R)=0$ and $\nul(\mathcal H_R)=N$ on the full constrained space; on the complement of the first-harmonic kernel the quadratic form is strictly coercive. On the bifurcated branch of Theorem~\ref{thm:branch}, the reduced Hessian $4\mathcal H_{ss}zz^T$ at a nonzero stationary point (see the proof of Theorem~\ref{thm:branch}) has one negative direction in the first-harmonic variable and $N-1$ zeros tangent to the orbit, recovering Morse index one and nullity $N-1$ on the slice. The unconstrained index equals the constrained index plus $\mathbf 1_{\{\mu>\mu_0\}}$, and the unconstrained nullity equals the constrained nullity plus $\mathbf 1_{\{\mu=\mu_0\}}$, by including the constant mode $\ell=0$. The identity $\mu_1-\mu_0=3/[(N-1)(N+2)]>0$ shows that the unconstrained threshold is always crossed before the constrained one as $\mu$ increases, which is the spectral origin of the saddle nature of $B_R$ in the free-volume topology even when it remains a strict constrained minimum. The index \eqref{eq:morseindex} is invariant under moment-preserving rescaling of the source and depends only on $\mu$ and $N$.
\end{remark}

\section{Exact translation derivative and the critical quartic}\label{sec:translation}
Write $\Omega_t=B_R(Rte_1)$ for a translation by $Rt$ in a fixed unit direction $e_1$. The sufficient support condition $a+R|t|<R$ guarantees that $\overline B_a\Subset\Omega_t$. The energy difference does not depend on $g$ since volume is preserved exactly. Let
\[
E(t)=\frac{K_g(\Omega_t)-K_g(B_R)}{SM^2R^{4-N}},\qquad t_{\max}=1-a/R.
\]
\begin{theorem}[Exact translation formula and nonlinear instability]\label{thm:translation}
For $|t|<t_{\max}$, the function $E$ satisfies
\begin{equation}\label{eq:series}
\begin{split}
E'(t)&=\frac12\sum_{\ell=0}^\infty c_\ell t^{2\ell+1}
\left[(1-t^2)D_\ell-\frac{2\mu}{N}\right],\\
c_\ell&=\binom{\ell+N-2}{\ell},\qquad D_\ell=\frac1{2\ell+N}+\frac1{2\ell+N+2}.
\end{split}
\end{equation}
The series is absolutely and locally uniformly convergent on this interval. In particular
\begin{align}\label{eq:translation}
E(t)={}&\frac{\mu_1-\mu}{2N}t^2
-\left[\frac{3N+7}{4(N+2)(N+4)}
+\frac{N-1}{4N}(\mu-\mu_1)\right]t^4+O(t^6).
\end{align}
If $\mu\ge\mu_1$, then $E'(t)<0$ for every $0<t<t_{\max}$, so $K_g(\Omega_t)<K_g(B_R)$ for every nonzero $t$ with $|t|<t_{\max}$. At $\mu=\mu_1$ the leading term at zero is strictly negative and quartic. No source differentiability is required.
\end{theorem}
The translation has nonzero degree-one tangent and is an exact fixed-volume curve. No volume correction is needed. The sign assertion is specific to the translated-ball family throughout the stated interval; it is not a classification of arbitrary distant shapes. In particular $\mu\ge\mu_1$ implies $t_{\max}<1-\sqrt{\mu_1}$, since $b<a^2$. The interval is genuinely local in high dimensions.

\subsection{Harmonic moments of the two boundary fluxes}
By scaling, take $R=1$ first. In the translated ball write $y=x-te_1$, $z=-te_1$; the source in these coordinates is $f(|y-z|)$. Put $A_t(\theta)=-\partial_\nu u_t(te_1+\theta)$ and $B_t(\theta)=-\partial_\nu v_t(te_1+\theta)$, and write $\langle w\rangle=S^{-1}\int_\sphere w\dd\theta$ for normalized surface average. Let $Y_\ell$ be a degree-$\ell$ spherical harmonic and $H_\ell(y)=|y|^\ell Y_\ell(y/|y|)$ its homogeneous harmonic polynomial. Green's formula and the harmonic mean-value property on spheres centered at $z$ give
\begin{equation}\label{eq:Amoment}
\langle A_tY_\ell\rangle=\frac1S\int f(|x|)H_\ell(x+z)\dd x=M H_\ell(z).
\end{equation}
All integrals against $f$ are over its support, which lies strictly inside the translated ball.

The Dirichlet solution of $-\Delta p=H_\ell$ on $B_1$ is
\[
p(y)=\frac{(1-|y|^2)H_\ell(y)}{2(2\ell+N)}.
\]
Green's formula first for $v_t$ against $H_\ell$ and then for $u_t$ against $p$ yields
\[
\langle B_tY_\ell\rangle
=\frac1{2S(2\ell+N)}\int f(|x|)(1-|x+z|^2)H_\ell(x+z)\dd x.
\]
For $G(y)=|y|^2H_\ell(y)$, $\Delta G=2(2\ell+N)H_\ell$ is harmonic. Its spherical mean over the radius-$r$ sphere centered at $z$ is exactly $G(z)+r^2\Delta G(z)/(2N)$. Indeed the spherical mean $m_G(r)$ solves $(r^{N-1}m_G'(r))'=r^{N-1}\Delta G(z)$ with its regular initial value at zero. Radial integration against $f$ now gives the second exact flux identity
\begin{equation}\label{eq:Bmoment}
\langle B_tY_\ell\rangle
=\frac M2\left(\frac{1-t^2}{2\ell+N}-\frac\mu N\right)H_\ell(z).
\end{equation}
These identities are valid for bounded radial sources, including discontinuous annuli, since only integration against polynomials is used.

\subsection{Adjacent harmonic degrees and summation}
Let $Z_\ell$ be the zonal reproducing kernel of degree $\ell$ at $e_1$ for normalized surface measure, i.e. $\langle Z_\ell Y_\ell\rangle=Y_\ell(e_1)$. Write $p=\theta\cdot e_1$. In particular $Z_0=1$, $Z_1=Np$ and $Z_2=(N+2)(Np^2-1)/2$. The flux identities and harmonic completeness imply
\begin{align}\label{eq:fluxseries}
A_t/M&=\sum_{\ell\ge0}(-t)^\ell Z_\ell,\notag\\
B_t/M&=\frac12\sum_{\ell\ge0}(-t)^\ell a_\ell(t)Z_\ell,\qquad
a_\ell(t)=\frac{1-t^2}{2\ell+N}-\frac\mu N .
\end{align}
The addition formula and Cauchy--Schwarz give $\|Z_\ell\|_\infty\le\dim\mathcal H_\ell$, where $\mathcal H_\ell$ is the spherical harmonic space. These dimensions grow at most polynomially in $\ell$, so the expansions converge locally uniformly for $-1<t<1$.

For each fixed admissible $t$, the Hadamard formula \eqref{eq:firstvariation} applies on a local collar around $\partial\Omega_t$. The fixed-domain justification in Appendix~\ref{sec:analytic} uses separation from the support and does not require the source to be radial relative to the center of that collar's ball. In particular a boundary translation velocity can be extended to agree with the translation near the boundary and to vanish near the support. The physical speed for $R=1$ is $p$. Thus $E'(t)=-\langle p A_tB_t\rangle/M^2$; the volume term vanishes.

Multiplication by $p$ couples only adjacent harmonic degrees: a solid harmonic multiplied by a linear polynomial decomposes into a harmonic of the next degree and $|y|^2$ times one of the preceding degree. For $N>2$ the Gegenbauer representation $Z_\ell(p)=(2\ell+N-2)C_\ell^{(N-2)/2}(p)/(N-2)$ and the three-term recurrence give coefficient $(\ell+1)/(2\ell+N)$ for $Z_{\ell+1}$ in $pZ_\ell$. Since $\langle Z_{\ell+1}^2\rangle=\dim\mathcal H_{\ell+1}$, the adjacent coupling is
\[
\langle pZ_\ell Z_{\ell+1}\rangle
=\frac{\ell+1}{2\ell+N}\dim\mathcal H_{\ell+1}
=\binom{\ell+N-2}{\ell}=c_\ell.
\]
For $N=2$, $Z_0=1$, $Z_\ell=2\cos(\ell\vartheta)$ for $\ell\ge1$ with $p=\cos\vartheta$. Fourier orthogonality instead gives $c_\ell=1$, the same binomial formula. In particular $c_0=1$ and $c_1=N-1$ in all dimensions.

Substituting \eqref{eq:fluxseries} in the first variation and using adjacent-degree orthogonality gives
\[
E'(t)=\frac12\sum_{\ell\ge0}c_\ell t^{2\ell+1}
(a_\ell(t)+a_{\ell+1}(t)).
\]
The sign comes from $(-t)^\ell(-t)^{\ell+1}=-t^{2\ell+1}$. Absolute local uniform convergence justifies multiplication, integration and regrouping. This proves \eqref{eq:series} at unit radius. Its first two terms give
\[
E'(t)=\frac t2(a_0(t)+a_1(t))
       +\frac{N-1}{2}t^3(a_1(t)+a_2(t))+O(t^5).
\]
Integration from zero yields \eqref{eq:translation}; explicitly the quartic coefficient before simplification is
\[
\frac18\left[-\frac1N-\frac1{N+2}
+(N-1)\left(\frac1{N+2}+\frac1{N+4}-\frac{2\mu}{N}\right)\right].
\]
At $\mu=\mu_1$ this equals $-(3N+7)/(4(N+2)(N+4))$.

For $\mu\ge\mu_1$ and $0<t<1-a$, all the brackets in \eqref{eq:series} are strictly negative: the largest occurs at $\ell=0$ and is bounded above by
\[
(1-t^2)\frac{2\mu_1}{N}-\frac{2\mu_1}{N}
=-\frac{2\mu_1}{N}t^2<0 .
\]
Every $c_\ell$ is positive, which proves strict decrease for positive $t$. Radial symmetry makes $E$ even. Finally, for general $R$, the scaling $\widetilde u(y)=R^{N-2}u(Ry)$, $\widetilde f(y)=R^N f(Ry)$ preserves $M,\mu$, divides the support radius by $R$, and gives the squared-state integral scaling factor $R^{4-N}$. This proves all assertions. \hfill$\square$

\paragraph{Cross-check against the degree-one Hessian.}
The initial translation speed is $Re_1\cdot\theta$; its boundary $L^2$ norm squared is $SR^{N+1}/N$. Using \eqref{eq:low} gives precisely the quadratic coefficient $SM^2R^{4-N}(\mu_1-\mu)/(2N)$. For $N=2$ and $R=1$, the critical expansion reads $-13\pi M^2 t^4/48+O(t^6)$ for the unnormalized energy difference. A separate exact-state calculation, described in Section~\ref{sec:checks}, provides an independent test of the quartic coefficient.

\section{Concentric radii and the degree-zero threshold}\label{sec:radius}
The exact radial expression also makes it possible to settle the free-volume critical case without any higher-order shape differentiability. Directly differentiating $\int_{B_s}u_s^2$, using $\partial_su_s=Ms^{1-N}$ and zero boundary trace, proves
\begin{equation}\label{eq:radialderiv}
\frac{\dd}{\dd s}K_g(B_s)=Ss^{N-1}(g-q(s)),
\qquad q(s)=\frac{M^2}{2N}(s^2-b)s^{2-2N}.
\end{equation}
For $t=(s-R)/R$ this gives the dimensionless exact energy difference
\begin{equation}\label{eq:radialint}
\frac{K_{g_*}(B_{R(1+t)})-K_{g_*}(B_R)}{SM^2R^{4-N}}
=\frac1{2N}\int_1^{1+t}[(1-\mu)x^{N-1}-(x^2-\mu)x^{1-N}]\dd x.
\end{equation}
\begin{proposition}[Critical radius expansion]\label{prop:radius}
For sufficiently small signed $t$,
\begin{align}\label{eq:cubic}
\frac{K_{g_*}(B_{R(1+t)})-K_{g_*}(B_R)}{SM^2R^{4-N}}
&=\frac{(N-2)-(N-1)\mu}{2N}t^2\notag\\
&\quad+\frac{(N-2)+(N-1)\mu}{6N}t^3+O(t^4).
\end{align}
For $N\ge3$ and $\mu=\mu_0$, the leading term is $(N-2)t^3/(3N)$, hence both signs occur arbitrarily close to the stationary ball along concentric radii.
\end{proposition}
\begin{proof}
The integrand of \eqref{eq:radialint} is analytic in $x$ near one, vanishes there, and its first two derivatives at one give the displayed coefficients after integration. For comparison with the fold, differentiation of \eqref{eq:radialderiv} gives
\begin{equation}\label{eq:qprime}
q'(s)=\frac{M^2}{N}s^{1-2N}[(N-1)b-(N-2)s^2],
\qquad q''(R)=-\frac{2M^2(N-2)}{N}R^{2-2N}\quad(\mu=\mu_0).
\end{equation}
At equality this also gives the cubic by differentiating $Ss^{N-1}(g_*-q(s))$. For $N=2$, $\mu>0$ entails $Q_0<0$ by \eqref{eq:low}.
\end{proof}
The radius change varies volume and the relative source moment; translation preserves volume and changes the relative position of the fixed source. Neither requires derivatives of $f$. To construct stationary noncentered domains one must eliminate the higher harmonic modes, as done in Section~\ref{sec:bifurcation}.

\section{Volume slices, stability and rigidity}\label{sec:slices}
\subsection{An exact chart for nearby slices}
Let $X_0=\{\psi\in\X(\sphere):\int_\sphere\psi=0\}$. For a volume radius $s$ close to $R$ and $\psi\in X_0$ small, write
\begin{equation}\label{eq:chart}
\rho(s,\psi)=s-R+\vcor(s,\psi)+\psi,\qquad
\int_\sphere(s+\vcor(s,\psi)+\psi)^N\dd\theta=Ss^N.
\end{equation}
The scalar implicit function theorem produces smooth $\vcor$ with $\vcor(s,0)=0$ and $D_\psi \vcor(s,0)=0$. The chart is onto a neighbourhood of the reference graph: choose $s$ equal to the radius of a ball of the same volume and $\psi=\rho-\overline\rho$, where $\overline\rho=S^{-1}\int\rho$. Uniqueness of the correction, locally and also by monotonicity of the scalar volume in a positive radial interval, yields \eqref{eq:chart}. Set $r=s+\vcor+\psi$ and $T h=h+D_\psi \vcor[h]$. Differentiating the volume constraint once and twice gives exactly
\begin{align}\label{eq:correct}
D_\psi \vcor[h]&=-\frac{\int_\sphere r^{N-1}h\dd\theta}{\int_\sphere r^{N-1}\dd\theta},\\
D_\psi^2 \vcor[h,k]&=-(N-1)\frac{\int_\sphere r^{N-2}(Th)(Tk)\dd\theta}{\int_\sphere r^{N-1}\dd\theta}.\label{eq:correct2}
\end{align}
In particular $D^2_\psi \vcor(R,0)[h,k]=-(N-1)(SR)^{-1}\int hk$. Because $h$ has zero mean, the numerator in \eqref{eq:correct} is the integral of $(r^{N-1}-s^{N-1})h$. The denominator has a positive uniform lower bound, and smoothness of $\vcor$ gives $|\vcor|\le C\|\psi\|_{\X}^2$. Thus
\begin{equation}\label{eq:chartbound}
\|Th-h\|_{\Hs}\le C\|\psi\|_{\X}\|h\|_{\Hs},
\qquad |D_\psi^2\vcor[h,k]|\le C\|h\|_{\Hs}\|k\|_{\Hs}.
\end{equation}
The second inequality follows from \eqref{eq:correct2}, the uniformly bounded weights and the $L^2$ bound of $T$. The corrected perturbation $\vcor+\psi$ has norm equivalent to $\|\psi\|_{\Hs}$, uniformly: its mean-zero projection is $\psi$, and integration of the first estimate in \eqref{eq:chartbound} along the straight segment gives $|\vcor|\le C\|\psi\|_{\X}\|\psi\|_{\Hs}$. These facts control the chart derivatives in the weak norm.

Define $F_s(\psi)=\K_{g_*}(\rho(s,\psi))$. For any other constant $g$, the corresponding function differs by $(g-g_*)Ss^N/N$, a constant on the slice. The chain rule gives
\begin{equation}\label{eq:slicehessian}
D^2F_s(\psi)[h,k]=D^2\K_{g_*}(\rho)[Th,Tk]+D\K_{g_*}(\rho)[D^2_\psi \vcor[h,k]].
\end{equation}
The second term is essential away from the reference stationary graph; $\rho$ need not be stationary with respect to $K_{g_*}$. By Theorem~\ref{thm:continuity} and \eqref{eq:chartbound}, uniformly for $s,\psi$ in a small product neighbourhood,
\begin{align}\label{eq:slicecompare}
\left|D^2F_s(\psi)[h,k]-D^2\K_{g_*}(0)[h,k]\right|
&\le C(|s-R|+\|\psi\|_{\X})\|h\|_{\Hs}\|k\|_{\Hs}.
\end{align}
Indeed the Hessian difference at $\rho$ is bounded by \eqref{eq:twonorm}, the correction of both directions by \eqref{eq:chartbound} and boundedness of the reference Hessian, and the last term of \eqref{eq:slicehessian} by \eqref{eq:firstsmall} and \eqref{eq:chartbound}. This is the uniform estimate needed even on slices whose centers are not stationary for the reference price.

\subsection{Proof of Theorem~\ref{thm:main}}
If $\mu<\mu_0$, Proposition~\ref{prop:spec} gives $D^2\K_{g_*}(0)[h,h]\ge 2c_0\|h\|_{\Hs}^2$ for some $c_0>0$. By \eqref{eq:twonorm}, shrinking the $\X$ graph ball yields $D^2\K_{g_*}(\rho)[h,h]\ge c_0\|h\|_{\Hs}^2$. Use $D\K_{g_*}(0)=0$ and Taylor's formula with integral remainder along $t\rho$:
\[
\K_{g_*}(\rho)-\K_{g_*}(0)=\int_0^1(1-t)D^2\K_{g_*}(t\rho)[\rho,\rho]\dd t
\ge \frac{c_0}{2}\|\rho\|_{\Hs}^2.
\]
For $\mu<\mu_1$ the same reference coercivity holds on $X_0$. Equation \eqref{eq:slicecompare} gives, with a possibly smaller neighbourhood and $c_0$,
\begin{equation}\label{eq:slicepos}
D^2F_s(\psi)[h,h]\ge c_0\|h\|_{\Hs}^2\qquad(h\in X_0)
\end{equation}
for all $s$ near $R$ and all $\psi$ in a common convex small $\X$ ball. Since $F_s$ is stationary at zero (its ball has constant flux and its variations preserve volume), integrating the Hessian again gives
\begin{equation}\label{eq:uniformdeficit}
F_s(\psi)-F_s(0)\ge \frac{c_0}{2}\|\psi\|_{\Hs}^2.
\end{equation}
For $s=R$ the norm equivalence after \eqref{eq:chartbound} gives \eqref{eq:freecoerc} on the exact volume constraint.

If $\mu>\mu_0$, changing the radius decreases energy for sufficiently small nonzero $t$ by \eqref{eq:cubic}; at attainable $\mu=\mu_0$, choose the sign of its cubic term. If $\mu>\mu_1$, translating decreases energy to second order by \eqref{eq:translation}; at $\mu=\mu_1$ the quartic is strictly negative. These curves consist of smooth boundaries and lie in the appropriate graph neighbourhoods. In every one of these regimes a smooth harmonic of sufficiently large degree has $Q_\ell>0$. Its small straight graph perturbation (in the constrained case with the correction $\vcor(R,tY_\ell)$) increases energy to second order. This proves the saddle assertions and completes the classification. \hfill$\square$

\subsection{Proof of Theorem~\ref{thm:rigidity}}
From \eqref{eq:slicepos} and stationarity of every centered slice ball,
\begin{equation}\label{eq:gradmon}
DF_s(\psi)[\psi]\ge c_0\|\psi\|_{\Hs}^2.
\end{equation}
Thus every stationary point of $F_s$ within the common convex chart is $\psi=0$, and \eqref{eq:uniformdeficit} gives the quantitative minimum there. A domain with constant product $q=g$ is slice-stationary by \eqref{eq:firstvariation}; the choice of constant in the functional is immaterial on that slice. Conversely slice stationarity implies constant flux: by \eqref{eq:graphfirst}, the tangent graph speeds satisfy $\int r^{N-1}k=0$, and the derivative vanishes on all such speeds. The tangent space is exactly the image of $T$ in \eqref{eq:correct}, since each speed can be decomposed into its mean-zero part and scalar adjustment. The continuous density $g-U_\rho W_\rho$ is then constant by testing against smooth functions and subtracting the weighted mean. This gives the equivalence. The onto property of \eqref{eq:chart} therefore excludes noncentered solutions near $B_R$ if $\mu<\mu_1$.

For fixed prescribed $g$, a centered ball of radius $s$ is a solution precisely when $q(s)=g$. At $\mu=\mu_0$ and $N\ge3$, the rigidity hypothesis holds since $\mu_0<\mu_1$. Equation \eqref{eq:qprime} shows $q'(R)=0$ and $q''(R)<0$. Choose a small radius interval on which $q$ is strictly increasing to $R$ and strictly decreasing after $R$. The two endpoint values are below $g_*$. Restrict $g$ to a sufficiently small common interval around $g_*$ to obtain exactly two, one or zero solutions as stated. This gives counts for all nearby shapes, not only radial candidates. Taylor expansion of $q$ gives, for $d=(g_*-g)/(M^2R^{4-2N})>0$,
\begin{equation}\label{eq:fold}
\frac{s_\pm-R}{R}=\pm\sqrt{\frac{N}{N-2}}\sqrt{d}+O(d).
\end{equation}
The outer branch $s_+>R$ has normalized moment $b/s_+^2<\mu_0$, the inner branch $s_-<R$ has $b/s_-^2>\mu_0$. For both sufficiently near $R$ this moment is below $\mu_1$. Theorem~\ref{thm:main}, applied at each branch with price $g=q(s_\pm)$, supplies the stability labels. This proves Theorem~\ref{thm:rigidity}. \hfill$\square$

\begin{remark}[Role of the variational proof]
The radial fold is a scalar consequence of the radial response. The uniform weak-norm estimate proves strict convexity in the shape directions on each nearby volume slice, even at the free-volume critical point. It gives a quantitative energy deficit and the stability type of the two branches. No continuation of a fold in nonradial source parameters is asserted in this paper.
\end{remark}

\section{The critical degree-one bifurcation}\label{sec:bifurcation}
\subsection{Normalization and constrained reduction}
Keep the source fixed and assume the critical radius
\begin{equation}\label{eq:attain}
R_*:=\sqrt{b/\mu_1}>a.
\end{equation}
Vary $R$ near $R_*$, set $\delta=\mu_1-\mu$, $\mu=b/R^2$, so the collar is uniform. Use $X=\X(\sphere)$, $Y=\Y(\sphere)$, with subscript $0$ for mean-zero graph functions and $\av h=S^{-1}\int_{\sphere}h$. In dimensionless variables the exact-volume chart is $r=1+\vcor(\psi)+\psi$, $\psi\in X_0$, $\av{r^N}=1$. The scalar implicit function theorem gives analytic $\vcor$, $\vcor(0)=D\vcor(0)=0$; this is the scaled version of \eqref{eq:chart}. Set
\begin{equation}\label{eq:F}
F(\psi,\delta)=\frac{K_g(\Omega(R,\psi))-K_g(B_R)}{SM^2R^{4-N}},\qquad R=\sqrt{b/(\mu_1-\delta)}.
\end{equation}
Here the physical graph is $Rr(\theta)\theta$ and $g$ cancels on the slice. By Lemma~\ref{lem:collar} and the fixed-reference argument below, $F:X_0\times\mathbb R\to\mathbb R$ and its normalized mean-zero gradient $G:X_0\times\mathbb R\to Y_0$ are real-analytic locally, with $D_\psi F[h]=\av{Gh}$. Explicitly let $Q=q/(M^2R^{4-2N})$ and
\begin{equation}\label{eq:G}
G=-r^{N-1}(Q-\overline Q_r),\qquad \overline Q_r=\frac{\av{r^{N-1}Q}}{\av{r^{N-1}}}.
\end{equation}
This follows from \eqref{eq:graphfirst} and $D\vcor[h]=-\av{r^{N-1}h}/\av{r^{N-1}}$. It is mean-zero and $G=0$ iff $q$ is constant. The chart and energy are $O(N)$-equivariant and invariant, respectively.

\begin{remark}[Dependence on $R$ with $f$ fixed]\label{rem:Rdep}
In this section the reference ball $B_{R_*}$ and the cutoff $\chi$ of Appendix~\ref{sec:analytic} are fixed once and for all. A domain of volume $|B_R|$ with dimensionless chart $r=1+\vcor(\psi)+\psi$ is the graph over $\partial B_{R_*}$ of $\rho=Rr-R_*$. The map $(R,\psi)\mapsto\rho$ is analytic from $(R_*-\varepsilon,R_*+\varepsilon)\times X_0$ into $X$, and $F$ is the composition of $\rho\mapsto\mathcal K_g(\rho)$, analytic by \eqref{eq:scalar} and Lemma~\ref{lem:collar}, with this map, normalized by the analytic nonvanishing factor $SM^2R^{4-N}$ (the radial value $K_g(B_R)$ is explicit). The source is never rescaled: $f$ is a fixed $L^\infty$ function throughout, and the scaling $\widetilde u(y)=R^{N-2}u(Ry)$ is used only to normalize $Q$ in \eqref{eq:G}. In particular no continuity of $R\mapsto R^Nf(R\,\cdot)$ in $L^\infty$ is needed. The correction $\vcor$ is analytic by the scalar implicit function theorem applied to $\av{(1+\vcor+\psi)^N}-1=0$ (scalar derivative $N$ at zero). The analytic boundary traces from Lemma~\ref{lem:collar} give analytic $Q$ in $Y=C^{1,\alpha}$: multiplication is continuous in this Banach algebra, $R$ is positive, and $R$ depends analytically on $\delta$. In \eqref{eq:G} the averaging map is bounded linear and the denominator stays positive. Thus products and scalar inversion preserve analyticity of $G$ into its closed mean-zero subspace.
\end{remark}

At $\psi=0$, $G=0$ for every $\delta$. Its derivative in $\psi$ has eigenvalue on degree $\ell\ge1$
\begin{equation}\label{eq:d}
d_\ell(\mu)=\frac{(\ell+N-1)(1-\mu)}{N}-\frac1{2\ell+N}.
\end{equation}
This is the Hessian in \eqref{eq:Q} divided by $M^2R^{3-2N}$: the dimensionless graph speed is $R h$ and the surface scaling is $R^{N-1}$. In particular $d_1=\delta$ and at $\delta=0$
\begin{equation}\label{eq:factor}
d_\ell^*=\frac{(\ell-1)(2\ell+3N)}{N(N+2)(2\ell+N)},\qquad
d_2^*=\frac{3N+4}{N(N+2)(N+4)}>0.
\end{equation}
Let $P$ denote the normalized $L^2$ orthogonal projection onto first harmonics $K=\{z\cdot\theta:z\in\mathbb R^N\}$. Put $X_+=(I-P)X_0$, $Y_+=(I-P)Y_0$; both $P$ and $I-P$ are bounded on the indicated spaces. The unit-sphere Dirichlet-to-Neumann operator $\Lambda$ maps $X$ to $Y$ with eigenvalues $\ell$. At the critical point the Hessian is
\[
L_*=A_*(\Lambda+(N-1)I)-(2\Lambda+NI)^{-1},
\qquad A_*=[N(N+2)]^{-1}.
\]
The symbol $L_*$ here denotes the boundary Hessian, not the pullback PDE operator $L$ in Lemma~\ref{lem:collar}.

\begin{lemma}\label{lem:iso}
$L_*:X_+\to Y_+$ is a bounded isomorphism. Its quadratic form bounds $c\|h\|_{\Hs}^2$ from below on $X_+$ for some $c>0$.
\end{lemma}
\begin{proof}
For any constant $\beta>0$, $\Lambda+\beta I:X\to Y$ is an isomorphism: solve the harmonic Robin problem $\partial_\nu w+\beta w=h$ on the unit ball with $h\in Y$. The coercive Robin variational problem has a unique weak solution; the classical oblique-derivative boundary regularity and estimate give $w\in C^{2,\alpha}$ with the corresponding bound (standard Schauder theory, \cite[Section 6.7]{GT}). The solution preserves the degrees by orthogonality or uniqueness. Its boundary trace gives the inverse. In particular this applies to $(\Lambda+I)|_{X_+}$ and to $2\Lambda+NI$. Thus $L_*$ differs from $A_*(\Lambda+I)$ by a compact map $X_+\to Y_+$: the order-zero inclusion $X\hookrightarrow Y$ is compact, and the Robin inverse term is compact by the same inclusion and a bounded inverse. The Fredholm index is zero. Its kernel is zero since the spherical harmonic coefficients obey \eqref{eq:factor} and $\ell\ge2$; completeness in $L^2$ applies to every $X$ function. This proves bijectivity and the bounded inverse. Finally $d_\ell^*\asymp 1+\ell$ for $\ell\ge2$, giving the form bound by the spherical Sobolev norm.
\end{proof}

Apply the analytic implicit function theorem to $(I-P)G(z\cdot\theta+w,\delta)=0$ using Lemma \ref{lem:iso}. In a fixed product neighbourhood there is a unique analytic $w=\mathcal W(z,\delta)\in X_+$ with $\mathcal W(0,\delta)=0$, $D_z\mathcal W(0,\delta)=0$. The latter follows since the Hessian at the centered ball preserves harmonic degrees for every $\delta$. Thus $\mathcal W=O(|z|^2)$ uniformly, and uniqueness gives $O(N)$ equivariance.

Define $\Phi(z,\delta)=F(z\cdot\theta+\mathcal W(z,\delta),\delta)$. The complement gradient vanishes and $D_z\Phi[\zeta]=\av{G\,\zeta\cdot\theta}$, hence critical points of $\Phi$ are exactly the full stationary graphs in the neighbourhood. Invariance implies $\Phi(z,\delta)=\mathcal H(s,\delta)$ with $s=|z|^2$: indeed the analytic restriction to $z=te_1$ is even in $t$, and rotations give the same value at $|z|e_1$. Its power series in $t^2$ defines analytic $\mathcal H$ even for signed $s$ near zero. We have $\mathcal H(0,\delta)=0$, $\mathcal H_s(0,\delta)=\delta/(2N)$ exactly. The normalization $\av{(z\cdot\theta)^2}=|z|^2/N$ is essential here.

For clarity the required uniform coercivity is a weak-form estimate, not just strong continuity of $D_\psi G$. Apply Theorem~\ref{thm:continuity} at reference $R_*$ and the exact-volume chart \eqref{eq:chart}. In the notation of \eqref{eq:slicehessian}, with $g=q(R_*)$, the chart term satisfies
\[
|D\K_g(\rho)[D^2\vcor[h,k]]|\le C\|\rho\|_{\X}\|h\|_{\Hs}\|k\|_{\Hs}
\]
by \eqref{eq:firstsmall} and \eqref{eq:chartbound} (the scalar correction has constant output). The first term differs from the critical Hessian by $O(|R-R_*|+\|\psi\|_X)\|h\|_{\Hs}\|k\|_{\Hs}$ by \eqref{eq:twonorm} and \eqref{eq:chartbound}; scaling to dimensionless graphs multiplies by bounded smooth factors. Consequently, in normalized coordinates,
\[
|D^2_\psi F(\psi,\delta)[h,k]-\av{h L_* k}|
\le C(|\delta|+\|\psi\|_X)\|h\|_{\Hs}\|k\|_{\Hs}.
\]
Together with Lemma~\ref{lem:iso} this gives uniform complementary positivity on a common small product neighbourhood. Thus for small $y\in X_+$,
\begin{equation}\label{eq:transmin}
F(z\cdot\theta+\mathcal W+y,\delta)\ge \Phi(z,\delta)+c\|y\|_{\Hs}^2.
\end{equation}
Integrate the complement Hessian on the segment from $\mathcal W$ to $\mathcal W+y$; its first variation there vanishes. The domain of this statement is a common small product neighbourhood. This also gives strict local transverse minimization, not merely formal elimination.

\subsection{Exact reduced quartic via translated-ball residual}
Put $p=\theta\cdot e_1$, $Z_1=Np$ and $Z_2=(N+2)(Np^2-1)/2$. The $Z_\ell$ are normalized spherical zonal reproducing kernels, so $\av{Z_2^2}=\dim\mathcal H_2=(N-1)(N+2)/2$. A translation by $Rt e_1$ has radial graph
\[
r_T(p)=tp+\sqrt{1-t^2+t^2p^2}.
\]
Its chart representative is $tp+w_T(t)$ after subtracting the mean, and the even remainder has no degree-one component. In particular
\begin{equation}\label{eq:wT}
w_T(t)=\frac{t^2}{N(N+2)}Z_2+O(t^4).
\end{equation}
The sphere centered at the origin and translated spheres are all the balls at this fixed volume; the projection of a translated ball is exactly the translation vector.

At unit dimensionless radius, let $p'$ be the cosine in the coordinates centered at the translated ball. Use the two flux harmonic identities and series \eqref{eq:fluxseries}, in the explicit normalization
\begin{equation}\label{eq:flux}
\frac{-\partial_\nu u}{M R^{1-N}}=\sum_{\ell\ge0}(-t)^\ell Z_\ell(p'),\qquad
\frac{-\partial_\nu v}{M R^{3-N}}=\frac12\sum_{\ell\ge0}(-t)^\ell a_\ell(t)Z_\ell(p'),
\quad a_\ell(t)=\frac{1-t^2}{2\ell+N}-\frac\mu N .
\end{equation}
For small $t$, the series and any fixed number of angular derivatives converge uniformly, for example by polynomial derivative bounds on spherical harmonics and exponential decay in $\ell$. One can equivalently use the explicit Poisson kernel. At $\mu=\mu_1$ set $a_\ell^0=a_\ell(0)$; then $a_0^0=1/[N(N+2)]$, $a_1^0=-a_0^0$, $a_2^0=1/(N+4)-\mu_1/N$. The product gives
\[
Q=\tfrac12\{a_0(t)-t(a_0^0+a_1^0)Z_1
  +t^2[(a_0^0+a_2^0)Z_2+a_1^0Z_1^2]\}+O(t^3).
\]
The first-degree coefficient vanishes at criticality. Direct substitution of the zonal polynomial gives
\[
Z_1(p)^2=N+\frac{2N}{N+2}Z_2(p).
\] Therefore its nonconstant term through order two is $-k_N t^2 Z_2$, where
\begin{equation}\label{eq:k}
k_N=\frac{2(N+3)}{(N+4)(N+2)^2}>0.
\end{equation}
In translated angular coordinates the expansion is $Q= a_0^0/2+t^2(C_0-k_N Z_2(p'))+O(t^3)$ with $C_0=-(1/N+1/(N+2))/2=-\mu_1/N$. On the graph parameterized about the origin, the translated direction is $r_T\theta-te_1$ (of unit length), hence $p'=r_Tp-t=p-t(1-p^2)+O(t^2)$. It follows that $Z_2(p')=Z_2(p)+O(t)$ in $Y$. The first-order nonconstant term is zero, so there is no second-order contribution from reparametrizing it. The weight $r_T^{N-1}=1+(N-1)tp+O(t^2)$ gives $\overline Q_{r_T}=a_0^0/2+t^2 C_0+O(t^3)$ since $\av{Z_2}=0$. Subtracting this weighted mean and multiplying by $-r_T^{N-1}$ in \eqref{eq:G} gives $k_N t^2 Z_2(p)+O(t^3)$, including its sign. Hence in $Y_+$,
\begin{equation}\label{eq:resid}
(I-P)G(tp+w_T(t),0)=k_N t^2 Z_2+O(t^3).
\end{equation}
It follows by Taylor expansion of the analytic gradient and Lemma \ref{lem:iso} that
\begin{equation}\label{eq:wred}
\mathcal W(te_1,0)-w_T(t)=-\frac{k_N}{d_2^*}t^2Z_2+O(t^3).
\end{equation}
For example subtract the complementary equations, use $\mathcal W,w_T=O(t^2)$ and the operator difference $O(t)$ to reduce the left-hand linear map to $L_*$. No assertion about a formal higher derivative of the original source is required.

By \eqref{eq:translation}, the translation energy at criticality is
\[
F(tp+w_T(t),0)=-c_Nt^4+O(t^6),\qquad
c_N=\frac{3N+7}{4(N+2)(N+4)}.
\]
Put $\eta=\mathcal W(te_1,0)-w_T(t)=-(k_N/d_2^*)t^2Z_2+O(t^3)$ by \eqref{eq:wred}. The gradient at the translated graph is $(I-P)G(tp+w_T,0)=k_Nt^2Z_2+O(t^3)$ by \eqref{eq:resid}, and the complement Hessian acts on $Z_2$ as $d_2^*$. Third derivatives of the analytic map $F$ are bounded uniformly on a fixed product neighbourhood, so Taylor's formula gives
\[
\Phi(te_1,0)-F(tp+w_T,0)=\av{G\,\eta}+\tfrac12 d_2^*\av{\eta^2}+O(t^5)
=-\frac{k_N^2\av{Z_2^2}}{2d_2^*}t^4+O(t^5),
\]
since $-k_N^2/d_2^*+k_N^2/(2d_2^*)=-k_N^2/(2d_2^*)$. Together with the translation energy this yields
\[
\Phi(te_1,0)=-\left(c_N+\frac{k_N^2\av{Z_2^2}}{2d_2^*}\right)t^4+O(t^5).
\]
Analytic evenness in $t$ (that is, analyticity of $\mathcal H$ in $s=t^2$) upgrades the remainder to $O(t^6)$. Thus the exact reduced quartic constant is
\begin{equation}\label{eq:B}
\boxed{B_N=c_N+\frac{N(N-1)(N+3)^2}{(N+4)(N+2)^2(3N+4)}
  =\frac{4N^3+13N^2+11N+14}{4(N+2)^2(3N+4)}>c_N.}
\end{equation}
Here the strict improvement follows from the nonzero transverse gradient. In particular,
\begin{equation}\label{eq:H}
\mathcal H(s,\delta)=\frac{\delta}{2N}s-B_Ns^2+O(|\delta|s^2+|s|^3).
\end{equation}
The remainder is analytic with the displayed vanishing factors, so it may be differentiated. The reduced coefficient is universal in dimension, with $B_2=3/16$, $B_3=68/325$.

\subsection{Subcritical symmetry breaking and constrained index}
\begin{theorem}\label{thm:branch}
Assume \eqref{eq:attain}. There exists a common $C^{2,\alpha}$ graph neighbourhood of the critical ball in which all constant-product-flux domains of volume $|B_R|$, for $R$ sufficiently close to $R_*$, are as follows (shrinking the neighbourhood and parameter range if necessary).
\begin{itemize}
\item For $\delta\le0$, only the centered ball.
\item For $\delta>0$, the centered ball and one rotational orbit of noncentered, genuinely nonspherical domains, with first-harmonic vectors $z=t_*(\delta)e$, $e\in\sphere$, where
\begin{equation}\label{eq:branch}
t_*^2(\delta)=\frac{\delta}{4NB_N}+O(\delta^2).
\end{equation}
These graphs are invariant under the subgroup of $O(N)$ fixing $e$ and have degree-two chart correction, relative to the translation by $Rt_* e$,
\[
-\frac{k_N}{d_2^*}t_*^2 Z_2(\theta\cdot e)+O(t_*^3).
\]
The second variation on the exact fixed-volume constraint has Morse index one and nullity $N-1$ (exactly the tangent space to the rotational orbit); they are constrained saddles. The centered ball is a strict constrained local minimum for $\delta>0$ and a saddle for $\delta\le0$.
\end{itemize}
The actual dimensionless radial graph on this branch is
\begin{equation}\label{eq:shape}
\begin{aligned}
r(\theta)&=1+t_*\,\theta\cdot e+t_*^2\left[-\frac{N-1}{2N}+\gamma_N Z_2(\theta\cdot e)\right]+O(t_*^3),\\
\gamma_N&=\frac1{N(N+2)}-\frac{2N(N+3)}{(N+2)(3N+4)}.
\end{aligned}
\end{equation}
The constant flux value on the branch is an output; the theorem does not prescribe it to be the centered-ball price at the same volume.
\end{theorem}
\begin{proof}
The reduced stationarity equation is $2z\mathcal H_s(|z|^2,\delta)=0$. For $z\ne0$, $\mathcal H_s=0$; near zero, $\mathcal H_{ss}=-2B_N+O(|\delta|+|s|)<0$. The analytic scalar implicit function theorem gives a unique signed solution $s_*(\delta)$ with \eqref{eq:branch} and sign that of $\delta$. This classifies all solutions because of the complementary implicit function theorem, the mean-zero volume chart, and Lemma~\ref{lem:collar}. Rotational invariance and uniqueness establish the stabilizer symmetry and the orbit, which is injectively parametrized by $e$ because of the first-harmonic projection. At $N=2$ this includes reflection symmetry about the axis.

By analyticity $\mathcal W(z,\delta)-\mathcal W(z,0)=O(|\delta|\,|z|^2)$, since $\mathcal W(0,\delta)=D_z\mathcal W(0,\delta)=0$. On the branch $\delta=O(t_*^2)$. Thus \eqref{eq:wred} gives the stated correction. Its leading nonzero degree-two term rules out any translated ball of volume $|B_R|$, because such a ball with the same first coordinate has exactly chart complement $w_T(t_*)$. A centered ball has zero first coordinate; all balls are thereby excluded on the nontrivial orbit. This is stronger than showing an energy extremum within translated balls.

In coordinates $\psi=z\cdot\theta+\mathcal W(z,\delta)+y$, the complement derivative at $y=0$ vanishes for every $z$, so the mixed block of the Hessian at $y=0$ is zero. The complementary block is positive coercive by \eqref{eq:transmin} or its Hessian proof. At a nonzero reduced stationary point the finite-dimensional Hessian is $4\mathcal H_{ss}zz^T$: one negative eigenvalue $4s_*\mathcal H_{ss}$ and $N-1$ zero eigenvalues tangent to the sphere. The coordinate map has invertible derivative (block triangular with identities), so the inertia and kernel of the constrained Hessian agree. The kernel is exactly the infinitesimal rotations of the orbit. A negative path and a positive complement path establish the saddle. The centered signs follow from \eqref{eq:H}, \eqref{eq:transmin}, or Theorem~\ref{thm:main}. The scalar volume correction satisfies $\vcor=-\frac{N-1}{2}\av{\psi^2}+O(\|\psi\|_X^3)$; here $\av{\psi^2}=t_*^2/N+O(t_*^3)$. Combining \eqref{eq:wT} with \eqref{eq:wred} thus proves \eqref{eq:shape}, including $\gamma_2=-3/8$. The conclusion describes the constrained critical set locally in a uniform neighbourhood; it does not contradict Theorem~\ref{thm:rigidity} at each fixed $\delta>0$, where a smaller neighbourhood can exclude the orbit.
\end{proof}

\section{Energy barriers, nonuniqueness and the stability scale}\label{sec:barrier}
\subsection{Translation-only barrier}
The exact translation formulas \eqref{eq:series}--\eqref{eq:translation} yield
\begin{equation}\label{eq:E}
E(t,\delta)=\frac{\delta}{2N}t^2-c_Nt^4+O(|\delta|t^4+t^6).
\end{equation}
This is analytic in $s=t^2,\delta$ near zero, by absolute local uniform convergence of the series. In a common small interval, for $\delta>0$, the positive barrier maximum and the positive first return to the center energy obey
\begin{align*}
t_b^2&=\frac{\delta}{4Nc_N}+O(\delta^2),&
E(t_b,\delta)&=\frac{\delta^2}{16N^2c_N}+O(\delta^3),\\
t_z^2&=\frac{\delta}{2Nc_N}+O(\delta^2),& E(t_z,\delta)&=0.
\end{align*}
Use the scalar implicit function theorem on $\partial_s E$ and $E/s$, respectively; both have strictly negative $s$-derivative at zero. The barrier is a strict maximum along translated balls only; near criticality \eqref{eq:resid} implies its complementary residual is nonzero (the parameter variation contributes $O(\delta t)=O(t^3)$). The uniform source-separated interval includes these displacements for small $\delta$. Choosing $t=\kappa\sqrt\delta$ with $\kappa^2>1/(2Nc_N)$ gives strictly negative energy, whereas the ball is a strict constrained local minimum. It is thus not a global fixed-volume minimizer among the support-separated shapes. This statement, like all global-sounding assertions of this subsection, is confined to translated balls (and support-separated shapes) with $|t|<1-a/R$; nothing is claimed beyond that interval.

\subsection{Reduced barrier and exact local minimax interpretation}
The full reduced analogue is stronger. Define $s_z(\delta)$ by $\mathcal H(s_z,\delta)=0$, $s_z>0$; the implicit function theorem on $\mathcal H/s$ gives $s_z=\delta/(2NB_N)+O(\delta^2)$. The stationary orbit is the top of the reduced barrier and
\begin{equation}\label{eq:height}
\mathcal H(s_*(\delta),\delta)=\frac{\delta^2}{16N^2B_N}+O(\delta^3).
\end{equation}
This is smaller to leading order than the translation-only height since $B_N>c_N$. In a fixed small product neighbourhood of the coordinates $(z,y)$ in \eqref{eq:transmin}, fix a reduced endpoint $z=\kappa\sqrt\delta\,e$, $y=0$, with $\kappa^2>1/(2NB_N)$. Every continuous path in that neighbourhood from the center to the endpoint crosses $|z|^2=s_*(\delta)$, and \eqref{eq:transmin} bounds its maximum energy from below by \eqref{eq:height}. The radial reduced path $y=0$, $z=te$ attains this bound by the strict concavity of $\mathcal H$ as a function of $s$. This is an exact local minimax statement for these endpoints and confined paths, not a global mountain-pass theorem.

\begin{lemma}[Uniform physical graph distances]\label{lem:dist}
For radii $R,R'$ in a fixed small interval about $R_*$, let a domain of volume $|B_{R'}|$ have dimensionless chart $r'=1+\vcor(\psi')+\psi'$. In the physical graph about $B_R$ put $\rho=R'r'-R$. Uniformly for small $\psi'$,
\[
\|\rho\|_X\asymp |R'-R|+\|\psi'\|_X.
\]
For a nonspherical stationary domain on the slice $R'$ this is comparable to $|R'-R|+\sqrt{\delta'}$, where $\delta'=\mu_1-b/(R')^2>0$.
\end{lemma}
\begin{proof}
The upper bound follows from $\vcor(\psi')=O(\|\psi'\|_X^2)$ and bounded $R'$. Conversely, $R'=(\av{(R+\rho)^N})^{1/N}$, and the mean-value estimate on a compact positive interval gives $|R'-R|\le C\|\rho\|_{C^0}$. Subtracting the spherical mean yields $R'\psi'=\rho-\av{\rho}$; the mean-zero projection is bounded on $X$ and $R'$ is bounded away from zero. These prove the norm equivalence. On the nontrivial orbit $\psi'=t_*e\cdot\theta+\mathcal W(t_*e,\delta')$, whose norm is comparable to $t_*$ by boundedness of the first-harmonic projection and $\mathcal W=O(t_*^2)$. Apply \eqref{eq:branch}.
\end{proof}

\begin{corollary}[Optimal neighbourhood scale]\label{cor:scale}
Choose the common small exact-volume chart. For small $\delta>0$, the supremum of centered $X$-ball radii on which all admissible graph energies are at least the centered-ball energy is bounded above and below by positive constants times $\sqrt\delta$. The same scale holds for the fixed-volume physical radial graph norm, and for the maximal fixed-volume neighbourhood excluding noncentered stationary graphs. If volumes are allowed to vary, the maximal full graph neighbourhood of $B_R$ excluding nonspherical stationary domains has order $\delta$, rather than $\sqrt\delta$.
\end{corollary}
\begin{proof}
For $s\le C_0\delta$ with $C_0$ sufficiently small, \eqref{eq:H} gives $\mathcal H(s,\delta)\ge \delta s/(4N)$. A sufficiently small $X$ norm of order $\sqrt\delta$ ensures this condition by boundedness of the first-harmonic projection and keeps $y=\psi-z\cdot\theta-\mathcal W(z,\delta)$ in the common product neighbourhood. Then \eqref{eq:transmin} gives a lower bound by a positive constant times $\delta|z|^2+\|y\|_{\Hs}^2$, which also bounds $c\delta\|\psi\|_{\Hs}^2$ since $\mathcal W=O(|z|^2)$ in $X$. For the reverse bound the reduced endpoint just constructed has negative energy and $\|\psi\|_X=O(\sqrt\delta)$. Positivity of $R$ near $R_*$ and the scalar correction $\vcor(\psi)=O(\|\psi\|_X^2)$ make these two graph norms uniformly equivalent. This establishes matching orders, not an optimal numerical constant in the $X$ radius. The fixed-volume rigidity scale follows independently from the complete local classification and $t_*\asymp\sqrt\delta$, since the branch graph is comparable in $X$ norm to $t_*$. For unrestricted volumes, $R-R_*\asymp\delta$ by the explicit radius relation. Lemma~\ref{lem:dist} shows that stationary nonspherical domains with $R'\downarrow R_*$ approach $B_{R_*}$ and their distance from $B_R$ is bounded above by a constant times $\delta$ in the limit. Conversely, if $\|\rho\|_X<\varepsilon_0\delta$, then $|R'-R|\le C\varepsilon_0\delta$ and $|\delta'-\delta|\le C'\varepsilon_0\delta$ by smoothness of $b/(R')^2$. Choose $\varepsilon_0$ so that $\delta'\ge\delta/2$. Were the domain nonspherical and stationary, Lemma~\ref{lem:dist} would give $\|\rho\|_X\ge C_1\sqrt{\delta'}\ge C_1\sqrt{\delta/2}$, a contradiction for sufficiently small $\delta$. All these domains lie within the common local classification for small $\delta$. Thus the full rigidity radius has exactly order $\delta$.
\end{proof}

\subsection{Nonuniqueness at a common prescribed product flux}
\begin{corollary}\label{cor:price}
Let $g_{\mathrm{ns}}(R)$ be the constant product flux of the nonspherical orbit. As $\delta\downarrow0$,
\begin{equation}\label{eq:pricegap}
g_{\mathrm{ns}}(R)-q(R)=-M^2R^{4-2N}\frac{\mu_1}{N}t_*^2+O(M^2R^{4-2N}t_*^4).
\end{equation}
For this same fixed source and price there is also a centered ball $B_{\widehat R}$ with
\begin{equation}\label{eq:companionradius}
\widehat R=R\left[1-\frac{N+1}{3}t_*^2+O(t_*^4)\right].
\end{equation}
Thus the constant-product-flux problem without a prescribed volume has at least two geometrically distinct solutions near the critical ball (a rotational orbit and a centered ball). Their volumes differ.
\end{corollary}
\begin{proof}
Work first at $\delta=0$ in the normalized chart, with $Q=Q(\psi,\delta)$ the product pulled back to the original graph angle. Let $\psi_T(t)=tp+w_T(t)$ and $\psi_L(t)=tp+\mathcal W(te_1,0)$. Equations \eqref{eq:resid} and \eqref{eq:wred}, including the translated-angle change preceding them, give
\[
\begin{aligned} Q(\psi_T(t),0)&=Q(0,0)+t^2(C_0-k_N Z_2)+O(t^3),\\
\psi_L(t)-\psi_T(t)&=-\frac{k_N}{d_2^*}t^2Z_2+O(t^3),\qquad C_0=-\frac{\mu_1}{N}.\end{aligned}
\]
To identify the derivative of the unprojected product, use \eqref{eq:G} and the constancy of the base product:
\[ D_\psi G(0,0)[h]=-D_\psi Q(0,0)[h]+\av{D_\psi Q(0,0)[h]}. \] The derivative of the mean is linear, continuous and invariant under rotations. It vanishes on harmonics of degree two because their rotational average is zero. Thus
\[ D_\psi Q(0,0)[Z_2]=-L_* Z_2=-d_2^* Z_2. \]
Analyticity and $\|\psi_T\|_X=O(t)$ give
\[
Q(\psi_L(t),0)-Q(\psi_T(t),0)=k_N t^2 Z_2+O(t^3),\qquad
\av{Q(\psi_L(t),0)}=Q(0,0)+C_0t^2+O(t^3).
\]
For general $\delta$ the scalar $J(t,\delta)=\av{Q(tp+\mathcal W(te_1,\delta),\delta)}$ is analytic and even in $t$, by rotation invariance of the mean and equivariance of $\mathcal W$. Also $J(0,\delta)=q(R)/(M^2R^{4-2N})$. Hence its Taylor expansion is $J(0,\delta)+C_0t^2+O(|\delta|t^2+t^4)$. On the stationary orbit the product is constant, and $\delta=O(t_*^2)$, proving \eqref{eq:pricegap}. By \eqref{eq:radialflux},
\[
q'(R_*)=\frac{3 M^2 R_*^{3-2N}}{N(N+2)}>0.
\]
The inverse function theorem gives a unique companion radius near $R_*$, with $\widehat R-R=O(t_*^2)$. Expanding its radial price at $R$ and using $R-R_*=O(t_*^2)$ yields
\[
\widehat R-R= -\frac{M^2R^{4-2N}(\mu_1/N)}{q'(R_*)}t_*^2+O(Rt_*^4)
=-\frac{N+1}{3}Rt_*^2+O(Rt_*^4),
\]
which is \eqref{eq:companionradius}. The centered companion contains the support for small $\delta$ by the strict collar. This is nonuniqueness at common price, not a claim of coexistence with identical volume and price.
\end{proof}

\subsection{Exact planar conformal branch}\label{sec:planar}
In dimension two the local branch admits a closed form, which gives a separate check of the coefficient and an exact nonspherical solution. Identify the plane with $\mathbb C$, write $\mathbb D$ for the unit disk, and for real $h$ small put
\[
A=(1-2h^2)^{1/2},\qquad P_h(\zeta)=A\zeta+h\zeta^2,\qquad \Omega_h=R P_h(\mathbb D).
\]
The area is $\pi R^2(A^2+2h^2)=\pi R^2$. For $A>2|h|$ the polynomial is injective on the closed disk, since its difference quotient is $A+h(\zeta_1+\zeta_2)$. The domain contains $B_a$ whenever $R(A-|h|)>a$. These conditions hold for small $h$ near the critical radius.

\begin{proposition}\label{prop:planar}
For $N=2$, $\mu_1=3/4$, the fixed-volume product on the conformal boundary is exactly
\begin{equation}\label{eq:planarflux}
\frac{q(RP_h(e^{i\varphi}))}{M^2}=
\frac{A^2+h^2-\mu+Ah\cos\varphi}{4(A^2+4h^2+4Ah\cos\varphi)}.
\end{equation}
Thus the nonzero members are stationary precisely when $A^2=4\mu/3$, equivalently
\begin{equation}\label{eq:planarbranch}
h^2=\frac{2\delta}{3},\qquad g_{\mathrm{ns}}=\frac{M^2}{16}.
\end{equation}
For small positive $\delta$ they are the orbit of Theorem~\ref{thm:branch}. The dimensionless graph has first harmonic $t=h+O(h^3)$ and second harmonic $-3h^2\cos(2\theta)/4+O(h^3)$. The normalized energy along the conformal family is
\begin{equation}\label{eq:planarenergy}
F_h=\frac{3h^2}{16}+\frac{3-4\delta}{32}\log(1-2h^2).
\end{equation}
At the branch, $F_h=\delta^2/12+O(\delta^3)$, agreeing with the reduced barrier for $B_2=3/16$.
\end{proposition}
\begin{proof}
Write $\zeta=P_h^{-1}(x/R)$ for the disk coordinate. The point-source Dirichlet solution is $u_{\mathrm p}(x)=-M\log|\zeta|$, with mass $2\pi M$ at the origin. The difference $D=u-u_{\mathrm p}$ is radial and supported in $\overline B_a$: explicitly $D'(r)=(M-m(r))/r$ inside $B_a$, $D(a)=0$, extended by zero. Its distributional Laplacian gives $-\Delta D=f-2\pi M\delta_0$ and uniqueness (or cancellation of the logarithmic singularity) gives the asserted decomposition. Testing this compactly supported difference against $-|x|^2/4$ after a cutoff yields $\int D=-2\pi M b/4$. For any harmonic test $L$ on the domain, radial averaging gives $\int D L=L(0)\int D$. Therefore $-\partial_\nu u=M/(R|P'_h|)$ on the boundary. To compute the second flux, integrate $u$ against harmonic extensions of $e^{-ik\varphi}$ in disk coordinates, namely $|\zeta|^{|k|}e^{-ik\varphi}$. Green's formula gives the Fourier coefficients of $(-\partial_\nu v)|P'_h|/(MR)$: the point-source part is the Fourier moment of $(-\log r)|P'_h(re^{i\varphi})|^2$ with radial measure $r\dd r$ and harmonic test, and the compact correction contributes only to the zero Fourier coefficient. Indeed the harmonic test $L_k(x)=|\zeta|^{|k|}e^{-ik\arg\zeta}$ has $L_k(0)=\mathbf1_{k=0}$, so its contribution after normalization is
\[
\frac{1}{2\pi MR^2}\int_{B_a}D L_k\dd x
=-\frac{b}{4R^2}\mathbf1_{k=0}=-\frac{\mu}{4}\mathbf1_{k=0}.
\] More explicitly write $P_h=\sum_{j=1}^2 a_j\zeta^j$ with $a_1=A,a_2=h$. The entry of degree $i-j$ is
\[
i j a_i a_j\int_0^1(-\log r)r^{i+j+|i-j|-1}\dd r
=\frac{i j a_i a_j}{4\max(i,j)^2}.
\]
The resulting second trace times $|P'_h|/(MR)$ is $(A^2+h^2-\mu+Ah\cos\varphi)/4$. Division by $|P'_h|^2$ gives \eqref{eq:planarflux}. For $h\ne0$, matching the cosine coefficients forces $q/M^2=1/16$, and the constants then give $3A^2=4\mu$. All orientation rotations give the same branch. This exact computation is independent of the higher-mode elimination. Expanding $|P_h(e^{i\varphi})|$ and $\theta=\arg P_h(e^{i\varphi})=\varphi+h\sin\varphi+O(h^2)$ gives
\[
r(\theta)=1+h\cos\theta+h^2[-1/4-(3/4)\cos(2\theta)]+O(h^3).
\]
The first coefficient has odd dependence on $h$ by reflection, proving its stated remainder. In particular $\gamma_2=-3/8$ with $Z_2=2\cos(2\theta)$. Local uniqueness in Theorem~\ref{thm:branch} identifies the conformal orbit with that branch.

Finally $\partial_h P_h=A'\zeta+\zeta^2$ and the area-normal product in conformal boundary coordinates is $\operatorname{Re}(\partial_h P_h\,\overline{\zeta P_h'})=(1-6h^2)\cos\varphi/A$. Apply the first variation, divided by $2\pi M^2R^2$, and use
\[
\frac{q}{M^2}=\frac1{16}+\frac{3A^2-4\mu}{16|P'_h|^2},\qquad
\left\langle\frac{\cos\varphi}{|P'_h|^2}\right\rangle=-\frac{2h}{A(A^2-4h^2)}.
\]
For $x=2h/A$, $|x|<1$, the product of the two convergent geometric series gives
\[
|A+2he^{i\varphi}|^{-2}=\frac{1+2\sum_{j\ge1}(-x)^j\cos(j\varphi)}{A^2(1-x^2)}.
\]
Multiplying by $\cos\varphi$ and averaging yields $-x/[A^2(1-x^2)]$, the stated identity. These give $\partial_h F_h=h(4\delta-6h^2)/(8(1-2h^2))$. Integration from zero proves \eqref{eq:planarenergy}. In particular the planar centered companion at the common price is exactly $B_{R_*}$. The formulas hold for all small admissible $h$, not just stationary $h$.
\end{proof}
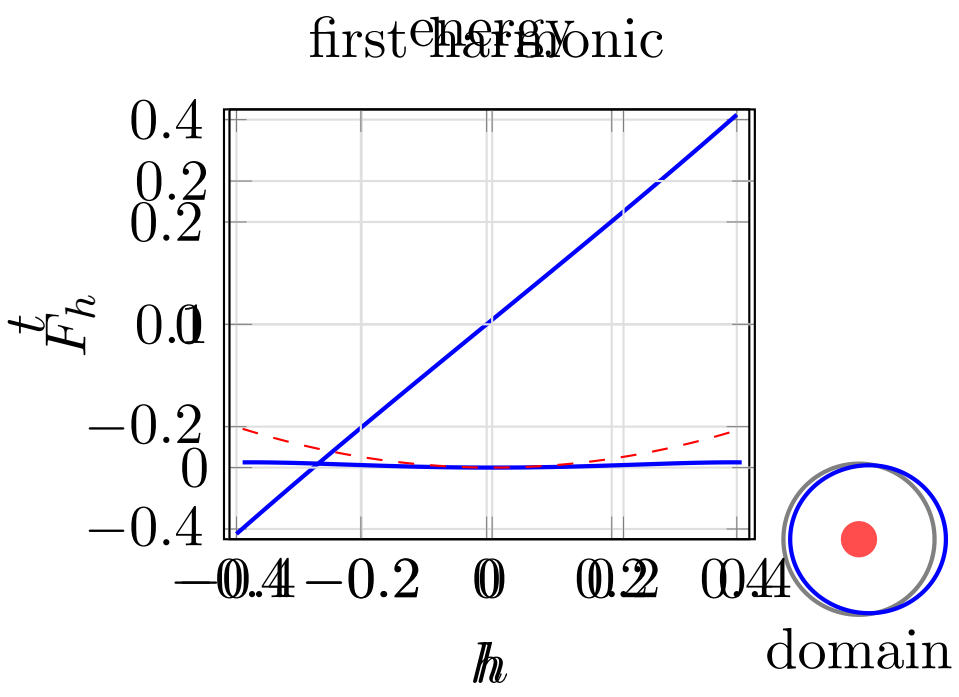
\begin{figure}[htbp]\centering
\begin{tikzpicture}[scale=1.0]
  % Panneau 1 : coordonnee harmonique de degre 1 t(h)
  \begin{axis}[
      width=0.32\textwidth,height=0.28\textwidth,
      xlabel={$h$},ylabel={$t$},
      xmin=-0.42,xmax=0.42,ymin=-0.42,ymax=0.42,
      title={first harmonic},
      grid=major,grid style={gray!25},
      samples=80]
    \addplot[blue,thick,domain=-0.4:0.4]{x+0.15*x^3};
  \end{axis}
  % Panneau 2 : domaine typique (presque un cercle)
  \begin{scope}[shift={(4.2,0)}]
    \draw[gray,thick,domain=0:360,samples=120] plot ({0.5*cos(\x)},{0.5*sin(\x)});
    \draw[blue,thick,domain=0:360,samples=200]
      plot ({0.5*(1+0.12*cos(\x)+0.03*cos(2*\x))*cos(\x)},
            {0.5*(1+0.12*cos(\x)+0.03*cos(2*\x))*sin(\x)});
    \fill[red!70] (0,0) circle (0.12);
    \node at (0,-0.72) {domain};
  \end{scope}
  % Panneau 3 : energie reduite vs approximation quartique
  \begin{axis}[
      at={(8.4,0)},anchor=south west,
      width=0.32\textwidth,height=0.28\textwidth,
      xlabel={$h$},ylabel={$F_h$},
      xmin=-0.4,xmax=0.4,ymin=-0.05,ymax=0.25,
      title={energy},
      grid=major,grid style={gray!25},
      samples=80]
    % F_h = 3h^2/16 + (3-4 delta)/32 log(1-2h^2), avec delta ~ 0.2
    \addplot[blue,thick,domain=-0.38:0.38]
      {0.1875*x^2+((3-0.8)/32)*ln(1-2*x^2)};
    \addplot[red,dashed,domain=-0.38:0.38]
      {0.1875*x^2};
  \end{axis}
\end{tikzpicture}
\caption{Branche conforme plane exacte pour la source annulaire fixe
$0.9<|x|<1$ : coordonnée harmonique de degré 1, domaine typique avec
disque centré et enceinte source, énergie conforme normalisée comparée
à sa quartiche dominante. Les équations \eqref{eq:planarbranch}--\eqref{eq:planarenergy}
génèrent les courbes.}\label{fig:planar}
\end{figure}

\section{Source profiles and rearrangement}\label{sec:examples}
\subsection{Profiles with prescribed moment}
The criteria are nonempty conditions on the source class. For a centered ball $f=C\mathbf 1_{B_a}$ with $0<a<R$, the normalized moment is $\mu=\frac{N}{N+2}a^2/R^2$. This profile is always a strict fixed-volume minimum at its stationary price; for $N\ge3$ a sufficiently small $a/R$ also gives an unconstrained minimum. In dimension two, no unconstrained minimum occurs even for arbitrarily concentrated positive sources.

For an annulus $f=C\mathbf 1_{a_-<|x|<a_+}$ with $0<a_-<a_+<R$,
\[
\mu=\frac{N}{N+2}\frac{a_+^{N+2}-a_-^{N+2}}{R^2(a_+^N-a_-^N)},
\]
which lies strictly between $a_-^2/R^2$ and $a_+^2/R^2$. A thin annulus near any radius $r_0\in(0,R)$ has moment close to $(r_0/R)^2$. Convex combinations of mass-normalized profiles depend affinely on the mixture parameter and attain any prescribed $\bar\mu\in(0,1)$. Both critical values (except the unattainable $\mu_0$ when $N=2$) are therefore realized by admissible bounded discontinuous sources. For the annulus $a-h<r<a$ with $\xi=1-h/a$,
\[
\frac{b}{a^2}=\frac{N}{N+2}\frac{1-\xi^{N+2}}{1-\xi^N}\longrightarrow 1>\mu_1\qquad(h\downarrow0),
\]
so sufficiently thin annuli satisfy $R_*>a$ in all dimensions. The explicit condition $(1-h/a)^2\ge\mu_1$ is sufficient, since $b>(a-h)^2$ for the annulus. In dimension two, the critical radius is strictly outside $(a-h,a)$ iff $h<a(1-1/\sqrt2)$; this gives bounded discontinuous examples for the exact conformal family.

\begin{figure}[htbp]
\centering
\begin{tikzpicture}
  % Panneau 1 : Q_0 et Q_1 en fonction de lambda
  \begin{axis}[
      width=0.45\textwidth,height=0.30\textwidth,
      xlabel={$\lambda$},ylabel={$Q_0,\,Q_1$},
      xmin=0,xmax=1,ymin=-1.2,ymax=1.2,
      title={seuils de moment},
      grid=major,grid style={gray!25},
      samples=100,legend pos=south east,legend style={font=\scriptsize}]
    % f1 moment = 0.903999681
    % mu(lambda) = 0.15 + lambda*(0.903999681-0.15)
    \addplot[blue,thick,domain=0:1]
      {(3-2*(0.15+0.753999681*x))};
    \addplot[red,thick,domain=0:1]
      {(0.8-(0.15+0.753999681*x))};
    \legend{$Q_0$ (volume libre),$Q_1$ (volume fixe)}
    \draw[gray,dashed] (axis cs:0.464191178,0) -- (axis cs:0.464191178,1);
    \draw[gray,dashed] (axis cs:0.862069330,0) -- (axis cs:0.862069330,1);
  \end{axis}
  % Panneau 2 : reponse radiale q(s) avec pli
  \begin{axis}[
      at={(0.5\textwidth,0)},anchor=south west,
      width=0.45\textwidth,height=0.30\textwidth,
      xlabel={$s$},ylabel={$q(s)$},
      xmin=0.95,xmax=1.20,ymin=0,ymax=0.35,
      title={reponse radiale (pli)},
      grid=major,grid style={gray!25},samples=120]
    % q(s) = (M^2/(2N))(s^2-b)s^{2-2N}, N=3, b=mu=4/5
    \addplot[blue,thick,domain=0.96:1.18]
      {(1/(2*3))*(x^2-0.8)*x^(2-2*3)};
  \end{axis}
\end{tikzpicture}
\caption{Gauche : valeurs propres $Q_0,Q_1$ pour le mélange normalisé
en masse de l'exemple \ref{ex:mix}. Les deux zéros distinguent la perte
de minimalité à volume libre et à volume fixe. Droite : réponse de flux
sans dimension au moment critique à volume libre pour $N=3$. Son maximum
est un pli ; la branche extérieure est un minimum à volume libre,
la branche intérieure un col près du pli.}\label{fig:phase}
\end{figure}
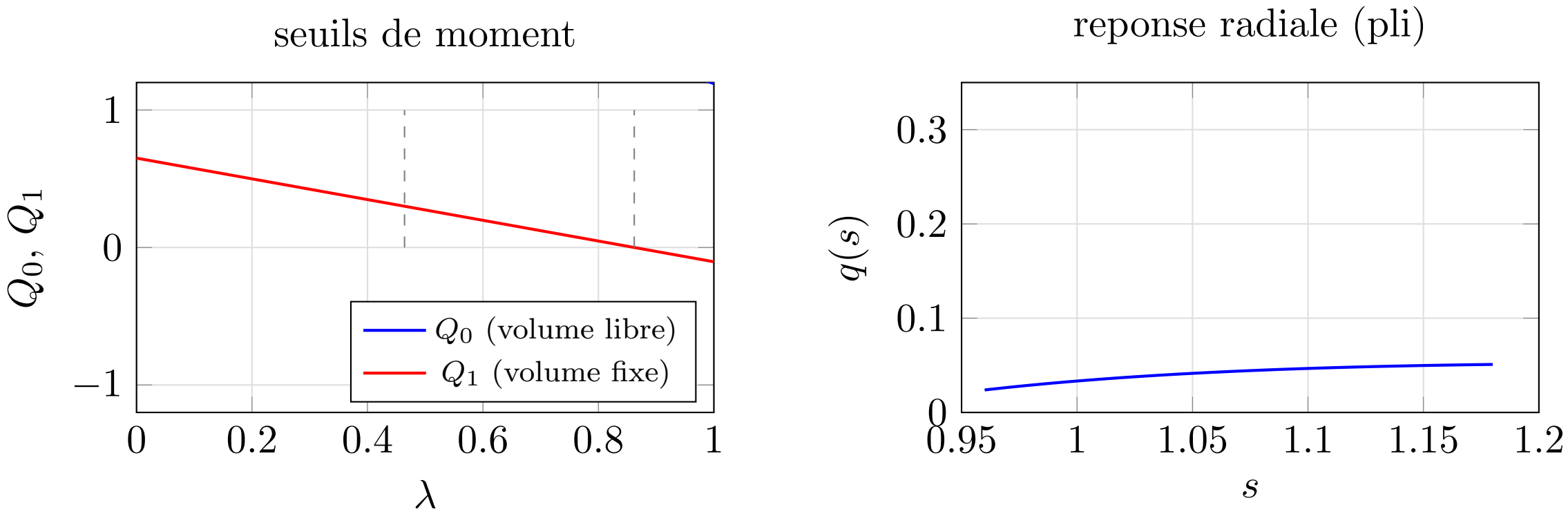

\begin{example}[An explicit transition in three dimensions]\label{ex:mix}
Set $N=3$, $R=M=1$. Let $f_0$ be the constant profile on $B_{1/2}$ and $f_1$ the constant profile on the annulus $0.92<r<0.98$, each normalized to radial mass one. Then $\mu(f_0)=0.15$ and $\mu(f_1)=\frac35(0.98^5-0.92^5)/(0.98^3-0.92^3)>0.8464>0.8$. Along $f_\lambda=(1-\lambda)f_0+\lambda f_1$ the moment is affine and both $Q_0,Q_1$ are affine in $\lambda$, with zeroes at $\lambda_0=(0.5-0.15)/(\mu(f_1)-0.15)$ and $\lambda_1=(0.8-0.15)/(\mu(f_1)-0.15)$. Numerically $\mu(f_1)=0.903999681$, $\lambda_0=0.464191178$ and $\lambda_1=0.862069330$. At $\lambda=\lambda_1$, the fixed source $f_{\lambda_1}$ has $b=\mu_1=4/5$, hence $R_*=1>0.98=a$. Its positive collar is $0.02$, so the three-dimensional critical regime satisfies \eqref{eq:attain}. Figure~\ref{fig:phase} displays the two transitions and the radial response near a fold.
\end{example}

\subsection{Consistency with decreasing radial sources}
Suppose $f$ is radially nonincreasing, supported in $\overline B_a$, $a<R$. By layer-cake representation its superlevel sets are centered balls of radii $a(t)\le a$, so $M=\frac1N\int_0^\infty a(t)^N\dd t$ and $J_2=\frac1{N+2}\int_0^\infty a(t)^{N+2}\dd t$. Hence
\begin{equation}\label{eq:decmoment}
\mu\le\frac{N}{N+2}\frac{a^2}{R^2}<\mu_1.
\end{equation}
By Theorem~\ref{thm:main}, the stationary ball is a quantitative strict fixed-volume minimum and is locally rigid as in Theorem~\ref{thm:rigidity}. Formula \eqref{eq:decmoment} shows that the constrained threshold and the translation instability at equality require a nonmonotone source. For a fixed decreasing radial source, classical Talenti rearrangement \cite{Talenti} gives $\int_\Omega u_\Omega^2\le\int_{B_R}u_{B_R}^2$ at equal volumes when the source is enclosed by both domains. For nonmonotone sources the rearranged datum is not the original datum, so this argument does not decide the fixed-source problem.

\section{Global Talenti comparison}\label{sec:talenti}
The strict local minimum estimates proved above control the energy deficit by the squared $H^{1/2}$ norm of a $C^{2,\alpha}$ graph perturbation. A separate global comparison is available for radially nonincreasing sources. We record it here for completeness; it is independent of the local classification.

For a fixed radially nonincreasing source $f$ supported in $\overline B_a$ and an admissible open set $\Omega$ of finite measure containing $\overline B_a$, the classical rearrangement theorem of Talenti~\cite{Talenti} gives
\begin{equation}\label{eq:talenti}
\int_\Omega u_\Omega^2\dd x\le\int_{B_R}u_{B_R}^2\dd x,\qquad R=\left(\frac{N|\Omega|}{S}\right)^{1/N}.
\end{equation}
Thus $K_{g_*}(\Omega)\ge K_{g_*}(B_R)$ at equal volume for the stationary price $g_*$. Any equality characterization requires the corresponding equality conditions in the rearrangement theorem; it is not inferred merely from the quantitative estimate below. The inequality~\eqref{eq:talenti} is a global comparison for the fixed monotone source under the stated support-inclusion condition.

Theorem 4 of Acampora, Lamboley and Mazari-Fouquer~\cite{ALMF} applies to nonzero bounded nonnegative data on open sets of finite measure in dimension $N\ge2$. Taking $j(t)=t^2$ satisfies their condition (1.3), since $j(t)-j(0)=t j'(t)/2$ for $t>0$. In the present support-enclosing class, $f^\sharp=f$ for every radially nonincreasing source (with zero extension). Dropping the nonnegative source-asymmetry term and using cancellation of the volume cost gives the following direct consequence of their theorem:
\begin{equation}\label{eq:almfchar}
K_{g_*}(\Omega)-K_{g_*}(B_R)
=\tfrac12\left(\int_{B_R}u_{B_R}^2\dd x-\int_\Omega u_\Omega^2\dd x\right)
\ge c\,\A(\Omega)^2,
\end{equation}
where $\A(\Omega)=\inf_{x\in\mathbb R^N}|\Omega\triangle B_R(x)|/|\Omega|$ and $c>0$ depends only on the dimension, volume, and the $L^1$ and $L^\infty$ norms of the fixed source. In particular for $f=\mathbf 1_{B_a}$, $\mu=\frac{N}{N+2}a^2/R^2<\mu_1$; more generally \eqref{eq:decmoment} keeps decreasing radial sources below the constrained threshold. This comparison is cited rather than claimed as a new theorem. The translation-minimized asymmetry vanishes for any ball of radius $R$, and does not by itself control displacement from the fixed source center or establish uniqueness of the centered minimizer.

The two estimates measure different aspects of stability and are not comparable in scale. The local $H^{1/2}$ bound~\eqref{eq:freecoerc} resolves the frequency dependence of smooth boundary perturbations, loses fixed-volume coercivity at the threshold $\mu_1$, and is the input to the bifurcation and rigidity statements of Sections~\ref{sec:slices}--\ref{sec:barrier}. The global bound~\eqref{eq:almfchar} holds for arbitrary admissible open sets, including distant shapes that may leave the graph neighbourhood, but does not resolve the moment thresholds $\mu_0$ and $\mu_1$. In particular, it does not substitute for the local classification at $\mu=\mu_1$, where the local Hessian has a kernel and the quadratic coercivity estimate fails. For nonmonotone sources such as thin annuli, the Talenti rearrangement argument does not decide the fixed-source problem, and no global quantitative comparison is claimed here.

\section{Computational verification}\label{sec:checks}
The supplementary file \texttt{Navier\_v5\_supplement.zip}, supplied with the manuscript, contains the three Python verification scripts, their original raw outputs, the two PDF figures, reproduction instructions and SHA-256 checksums. The general-dimensional results are proofs; none depends on numerical verification.

The translation checks compare the harmonic-flux series \eqref{eq:series} with direct integration of the exact state at unit radius. If $u_0$ is the radial state, then on $B_1(te_1)$ the state is $u_t=u_0+h_t$, where $h_t(x)=\frac{M}{N-2}(1-|(1-t^2)e_1+tx|^{2-N})$ for $N>2$ and $h_t(x)=M\log|(1-t^2)e_1+tx|$ for $N=2$. The correction is harmonic inside the translated ball, whose boundary satisfies $|(1-t^2)e_1+tx|=|x|$; hence it cancels the extended radial state there. A second check recovers the fluxes directly from the Poisson kernel,
\[
P_s(p)=\frac{1-s^2}{(1+2sp+s^2)^{N/2}},\quad
\frac{A_t}M=P_t,\quad
\frac{B_t}M=\frac12\left[(1-t^2)\int_0^1 r^{N-1}P_{tr^2}\dd r-\frac\mu N P_t\right],
\]
by integrating the harmonic expansion in \eqref{eq:fluxseries}. The supplied codes also check the radial fold, critical quadrupole residual and reduced quartic by symbolic algebra and finite-precision quadrature. The exact conformal solution of Proposition~\ref{prop:planar} independently confirms the planar branch, flux and barrier. For $N\ge3$ the nonspherical branch is established analytically, not by an independent nonlinear PDE solve. These computations are consistency checks and not interval certificates. Raw values, tolerances and figure-generation scripts are retained in the supplement.

\section{Conclusion}\label{sec:conclusion}
Two moment thresholds govern nonlinear shape stability for a fixed enclosed radial source. The degree-zero degeneracy yields a radial fold at $\mu_0$, with a nondegenerate local fold of the constant-product-flux solutions and a cubic instability along concentric radii. The degree-one degeneracy yields a negative reduced quartic at $\mu_1$, one subcritical rotational orbit of nonspherical constrained saddles of Morse index one and nullity $N-1$, an explicit local minimax energy barrier, and a sharp square-root stability scale in the fixed-volume topology (order $\delta$ in the full graph topology). The planar conformal branch provides an exact realization in dimension two, and the price shift gives nonuniqueness for the original constant-product-flux problem without a volume constraint. The constrained Morse index and nullity of Remark~\ref{rem:morse} complete the local spectral picture as functions of $\mu$, and the global Talenti comparison of Section~\ref{sec:talenti} provides a complementary asymmetry-based estimate for radially nonincreasing sources. Together these results explain the loss of local optimality and the coexistence of geometrically distinct stationary configurations at a common prescribed product flux.

Several questions remain outside the scope of the present analysis. The local reduction requires an attainable critical ball with a positive collar and does not address global bifurcation, support-crossing domains or arbitrary nonradial sources. The translation sign result is confined to the stated support-separated interval; nothing is claimed beyond it. The global Talenti comparison is stated for monotone sources and does not decide the fixed-source problem for nonmonotone sources such as thin annuli. The continuation of the nonspherical branch away from the critical moment, the interaction between the radial fold and the degree-one bifurcation, and the analogue of these thresholds for other fourth-order or coupled elliptic systems are natural directions for further work.

\appendix
\section{Fixed-domain differentiability and the two-norm estimate}\label{sec:analytic}
The expansion of the boundary product must be justified as an actual Fr\'echet derivative in graph variables. Its continuity in the strong graph norm alone is not enough for the coercive local estimate: the required Hessian comparison is in the weaker form norm. We prove both properties directly, using the fixed source and the collar separating it from the boundary.

\subsection{Pullback to the reference ball}
Choose $a<a_0<a_1<R$ and a smooth radial cutoff $\chi$ vanishing on $[0,a_0]$ and equal to one near $R$. For sufficiently small $\rho\in\X(\sphere)$ define
\[
T_\rho(r\theta)=(r+\chi(r)\rho(\theta))\theta,
\quad J_\rho=\det DT_\rho,
\quad A_\rho=J_\rho DT_\rho^{-1}DT_\rho^{-T}.
\]
Take $T_\rho(0)=0$. This is a $\X$ diffeomorphism $\overline B_R\to\overline\Omega_\rho$ equal to the identity near $\overline B_a$, with $J_\rho>0$. The coefficients $A_\rho,J_\rho$ depend smoothly on $\rho$ in $C^{1,\alpha}$, are uniformly elliptic (for $A_\rho$) and tend to $I,1$ at zero. In the proof below hats denote pullbacks of physical states. With $L_\rho=-\operatorname{div}(A_\rho\nabla)$,
\begin{equation}\label{eq:pullstate}
L_\rho\widehat u_\rho=f,\qquad L_\rho\widehat v_\rho=J_\rho\widehat u_\rho,
\qquad \widehat u_\rho=\widehat v_\rho=0\text{ on }\partial B_R.
\end{equation}
The first right-hand side is exactly $f$: the transformation fixes the support and a neighbourhood of it and is injective. This is the use of fixed spatial forcing. The pulled squared-state integral is $\int_{B_R}J_\rho\widehat u_\rho^2$.

\begin{lemma}[Strong analytic dependence]\label{lem:collar}
On a sufficiently small $\X$ graph ball the pulled states depend real-analytically on $\rho$ into $W^{2,p}(B_R)$ for each finite $p>1$. On a common outer collar they depend real-analytically into $C^{2,\alpha}$. Their pulled physical normal traces depend real-analytically into $C^{1,\alpha}$, hence locally Lipschitz into $W^{1,\infty}$.
\end{lemma}
\begin{proof}
The map $L_\rho$ in \eqref{eq:pullstate} is analytic from the graph space into the bounded operators from $C^{2,\alpha}(\overline B_R)$ with zero boundary trace to $C^{0,\alpha}(\overline B_R)$. Dirichlet Schauder solvability for $L_0=-\Delta$ and a Neumann series give the analytic inverse on a small graph ball \cite{GT}. The source need not be H\"older, so subtract fixed interior singular parts: choose a smooth radial cutoff $\eta=1$ on a neighbourhood of $\overline B_a$, supported strictly inside the region where $T_\rho$ is the identity; with reference physical states $u_0,v_0$ set $U_p=\eta u_0$, $V_p=\eta v_0$. These belong to $W^{2,p}$ for finite $p$ and are smooth on the cutoff transition, by interior elliptic regularity outside the support. Distributionally $L_\rho U_p=-\Delta U_p$, $L_\rho V_p=-\Delta V_p$, $J_\rho U_p=U_p$. Therefore the pulled states are $U_p+w$, $V_p+z_v$, where $w,z_v$ have zero trace and solve $L_\rho w=f+\Delta U_p$, $L_\rho z_v=J_\rho w+U_p+\Delta V_p$. The two fixed inhomogeneities vanish where $\eta=1$ and outside its support; on the transition they are smooth cutoff commutators. The analytic inverse thus gives $w,z_v$ real-analytic into $C^{2,\alpha}$. Uniqueness identifies their sums with the pulled weak solutions. This proves both asserted state regularities, including for discontinuous $f$. The same argument treats nearby volume radii using the constant component of $\rho$; the reference ball and cutoff remain fixed.

On the reference boundary, $n=x/R$, let $j_\rho=|J_\rho DT_\rho^{-T}n|$. The physical normal trace of $u$ pulled back to the sphere is
\begin{equation}\label{eq:conormal}
U_\rho=j_\rho^{-1}n\cdot A_\rho\nabla\widehat u_\rho.
\end{equation}
The fixed singular parts vanish there, and the coefficient factor is analytic into $C^{1,\alpha}$ with $j_\rho>0$. This gives the claimed analytic trace map. In particular operator Taylor remainders for $L_\rho$ are quadratic in the $\X$ increment as maps $C^{2,\alpha}\to C^{0,\alpha}$, without loss of derivatives.
\end{proof}

\subsection{Identification of the actual graph Hessian}
The scalar graph functional $\K_g(\rho)=K_g(\Omega_\rho)$ is already smooth since
\begin{equation}\label{eq:scalar}
\K_g(\rho)=\int_{B_R}J_\rho(g-\widehat u_\rho^2/2)\dd x.
\end{equation}
For any direction $k\in\X$, use the physical deformation $T_{\rho+\tau k}T_\rho^{-1}$. On compact interior sets, the $W^{2,p}$ differentiability permits Eulerian differentiation of the distributional equation with $f$ fixed: the Eulerian derivative $u'=\dot{\widehat u}\circ T_\rho^{-1}-V\cdot\nabla u$ belongs to $H^1$ and solves $-\Delta u'=0$. Differentiation of the zero material trace yields $u'=-U\phi$. Similarly $v'$ solves the second equation of \eqref{eq:linearstates}. The collar lemma provides strong Fr\'echet differentiability of the pulled traces. At a fixed graph the pointwise gradient chain rule in any strong direction, using the collar $C^2$ regularity, gives the material derivative $\nabla u'+D^2u\,V$ and similarly for $v$. Taking the normal component proves \eqref{eq:material}. The transport formula for the first variation follows from \eqref{eq:scalar} and these derivatives, giving precisely \eqref{eq:firstvariation}.

On the unit sphere set $r_\rho=R+\rho$ and $m_\rho=\theta\cdot\nu_\rho>0$ (pulled to the sphere). A graph velocity $k\theta$ has $\phi=m_\rho k$; the surface element is $r_\rho^{N-1}m_\rho^{-1}\dd\theta$. Hence
\begin{align}
D\K_g(\rho)[h]&=\int_\sphere(g-U_\rho W_\rho) r_\rho^{N-1}h\dd\theta,\label{eq:graphfirst}\\
D^2\K_g(\rho)[h,k]&=\int_\sphere (N-1)(g-U_\rho W_\rho)r_\rho^{N-2}hk\dd\theta\notag\\
&\quad-\big\langle D(U_\rho W_\rho)[k],r_\rho^{N-1}h\big\rangle.\label{eq:graphsecond}
\end{align}
The normal traces are pulled to the sphere by the graph parameterization. Formula \eqref{eq:graphsecond} holds for all H\"older directions, and is the actual Fr\'echet Hessian of \eqref{eq:scalar}. All subsequent weak operator extensions use density only in Sobolev spaces, not density of smooth functions in the big H\"older norm.

\subsection{Weak conormal estimates for the linearized states}
We identify spaces on $\partial B_R$ and $\sphere$ by the fixed scaling. Constants in estimates may depend on $f,R,N,\alpha$ and the chosen collar and graph radius. If $b_\rho$ is prescribed boundary data and $F_\rho\in L^2(B_R)$ is a pulled forcing, write $w_\rho$ for the weak solution of $L_\rho w_\rho=F_\rho$, $w_\rho|_{\partial B_R}=b_\rho\in\Hs$. Using a bounded trace right inverse $E:\Hs\to H^1(B_R)$, uniform ellipticity, and Poincar\'e on $H^1_0$, the variational equation gives
\begin{equation}\label{eq:weakbound}
\|w_\rho\|_{H^1}\le C(\|b_\rho\|_{\Hs}+\|F_\rho\|_{L^2}).
\end{equation}
For two graphs $\rho,\widetilde\rho$, subtraction and the same energy estimate give
\begin{align}\label{eq:weakdiff}
\|w_\rho-w_{\widetilde\rho}\|_{H^1}
&\le C\big(\|b_\rho-b_{\widetilde\rho}\|_{\Hs}+\|F_\rho-F_{\widetilde\rho}\|_{L^2}\notag\\
&\qquad +\|A_\rho-A_{\widetilde\rho}\|_{L^\infty}\|w_{\widetilde\rho}\|_{H^1}\big).
\end{align}
These estimates also hold for the coupled Eulerian derivatives. Their pullbacks $w_\rho,z_\rho$ solve, by \eqref{eq:linearstates},
\begin{equation}\label{eq:weakstates}
L_\rho w_\rho=0,\quad w_\rho=-U_\rho m_\rho k;\qquad
L_\rho z_\rho=J_\rho w_\rho,\quad z_\rho=-W_\rho m_\rho k.
\end{equation}
All boundary products are by $W^{1,\infty}$ multipliers with uniformly bounded norms and Lipschitz differences with respect to the $\X$ distance. The multiplier statement for $\Hs$ follows by interpolation between $L^2$ and $H^1$ (and for $\Hm$ by duality). Thus, with $d_{\rm gr}=\|\rho-\widetilde\rho\|_{\X}$,
\begin{align}\label{eq:stateweak}
\|w_\rho\|_{H^1}+\|z_\rho\|_{H^1}&\le C\|k\|_{\Hs},\notag\\
\|w_\rho-w_{\widetilde\rho}\|_{H^1}+\|z_\rho-z_{\widetilde\rho}\|_{H^1}&\le Cd_{\rm gr}\|k\|_{\Hs}.
\end{align}
Indeed the $z$ forcing difference equals $J_\rho(w_\rho-w_{\widetilde\rho})+(J_\rho-J_{\widetilde\rho})w_{\widetilde\rho}$, and the above bounds control both terms.

The weak conormal of any such solution is the $\Hm$ functional defined by
\begin{equation}\label{eq:weakconormal}
\langle\mathcal N_\rho(w_\rho,F_\rho),\zeta\rangle=\int_{B_R}A_\rho\nabla w_\rho\cdot\nabla E\zeta-\int_{B_R}F_\rho E\zeta.
\end{equation}
\begin{sloppypar}
It is independent of the extension because the weak equation holds for zero traces. Equations \eqref{eq:weakbound}--\eqref{eq:stateweak}, boundedness of $E$, and subtraction in \eqref{eq:weakconormal} give $\|\mathcal N_\rho(w_\rho,0)\|_{\Hm}+\|\mathcal N_\rho(z_\rho,J_\rho w_\rho)\|_{\Hm}\le C\|k\|_{\Hs}$, and the sum of their corresponding difference norms at $\rho,\widetilde\rho$ is at most $Cd_{\rm gr}\|k\|_{\Hs}$. The actual pulled physical normal fluxes of $u',v'$ are $j_\rho^{-1}$ times these conormals, as in \eqref{eq:conormal}. The surface Jacobian and its inverse are uniformly bounded and Lipschitz in $W^{1,\infty}$, so these fluxes satisfy the same estimates. For strong directions the linearized Dirichlet data are $C^{1,\alpha}$. Local boundary regularity gives $C^{1,\alpha}$ up to the outer boundary for the Eulerian states. In the weak conormal identity choose test extensions supported in that collar. Integrating by parts on parallel interior surfaces and passing to the boundary by continuity of $A_\rho\nabla w_\rho$ and integrability of its divergence gives precisely the classical conormal; the inner edge contributes zero. The same applies to $z_\rho$. Density in $H^{1/2}$ then extends the estimates.
\end{sloppypar}

\begin{theorem}[Two-norm Hessian continuity]\label{thm:continuity}
For $\rho,\widetilde\rho$ in a sufficiently small $\X$ graph ball, $h,k\in\X$, and fixed $g$ (or $g$ in a fixed bounded interval), there is a uniform constant $C$, allowed to depend on a bound for $|g|$, such that
\begin{equation}\label{eq:twonorm}
\left|D^2\K_g(\rho)[h,k]-D^2\K_g(\widetilde\rho)[h,k]\right|
\le C\|\rho-\widetilde\rho\|_{\X}\|h\|_{\Hs}\|k\|_{\Hs}.
\end{equation}
The Hessians extend to bounded bilinear forms on $\Hs$, and for $g=g_*$,
\begin{equation}\label{eq:firstsmall}
|D\K_{g_*}(\rho)[h]|\le C\|\rho\|_{\X}\|h\|_{\Hs}.
\end{equation}
\end{theorem}
\begin{proof}
Write $d_{\rm gr}=\|\rho-\widetilde\rho\|_{\X}$. The conormal estimates control the leading terms $\partial_\nu u',\partial_\nu v'$ of the material derivatives in $\Hm$ and their differences. To treat the remaining terms, $H_\rho$ is uniformly bounded in $C^{0,\alpha}$ with Lipschitz differences in that norm; $U_\rho,W_\rho$ are bounded and Lipschitz in $C^{1,\alpha}$ by Lemma~\ref{lem:collar}. In \eqref{eq:material}, the normal velocity $m_\rho k$ is a bounded multiplier times $k$, and the pulled tangential velocity is $k(\theta-m_\rho\nu_\rho)$. Tangential derivatives of the normal traces involve only first derivatives of those traces and the surface metric. They are thus uniformly bounded in $L^\infty$ with Lipschitz differences. The terms of order zero in \eqref{eq:material} are all multiplication of $k$ by uniformly bounded coefficients with $O(d_{\rm gr})$ differences in $L^\infty$. As operators $\Hs\to\Hm$, they are controlled by $\Hs\hookrightarrow L^2\hookrightarrow\Hm$; no H\"older multiplier theorem for the curvature is required.

Multiplication of the material derivatives by $W_\rho,U_\rho$ is bounded on $\Hm$ and Lipschitz by the $W^{1,\infty}$ product estimate. We conclude that $D(U_\rho W_\rho)[k]$ is bounded in $\Hm$ by $C\|k\|_{\Hs}$, with difference at most $Cd_{\rm gr}\|k\|_{\Hs}$. In \eqref{eq:graphsecond}, multiply the test function by $r_\rho^{N-1}$, another bounded Lipschitz multiplier on $\Hs$; its difference is $O(d_{\rm gr})$. The remaining integral term of \eqref{eq:graphsecond} is bounded by the product of the $L^2$ norms and the $L^\infty$ norm of its coefficient, with Lipschitz difference in that coefficient. This proves \eqref{eq:twonorm}, as well as uniform boundedness. Finally $D\K_{g_*}(0)=0$ and \eqref{eq:graphfirst} with the Lipschitz trace estimates proves \eqref{eq:firstsmall}. Alternatively integrate the uniformly bounded Hessian against $\rho$ on a small straight segment.
\end{proof}
\begin{remark}[Two norms]
The strong norm defines a regular graph neighbourhood and controls curvature coefficients; the weaker form norm measures the energy deficit. The proof does not give a whole $H^{1/2}$ neighbourhood of admissible domains or a $C^{1,\alpha}$ stability theorem. In particular the constants are local in the chosen graph topology.
\end{remark}

\section*{Declaration of AI assistance}
AI-based tools were used to assist mathematical exploration, draft preparation, symbolic and numerical consistency checks, language editing, LaTeX formatting, and bibliographic checks. The authors take full responsibility for the mathematical statements, proofs, references, and final text.

\end{document}